\documentclass{amsart}
\usepackage[T1]{fontenc}
\usepackage{lmodern}
\usepackage{amsmath,amssymb,amsthm}
\usepackage[hidelinks]{hyperref}
\usepackage[margin=3cm]{geometry}

\usepackage{tikz}
\tikzset{dot/.style={circle,fill,inner sep=1pt},wdot/.style={circle,draw,fill=white,inner sep=1pt},sq/.style={rectangle,fill,inner sep=1.5pt},lab/.style={font=\scriptsize,inner sep=1.5pt}}

\newtheorem{theorem}{Theorem}[section]
\newtheorem{lemma}[theorem]{Lemma}
\newtheorem{proposition}[theorem]{Proposition}
\newtheorem{corollary}[theorem]{Corollary}

\newtheorem*{theoremA}{Theorem A}
\newtheorem*{theoremB}{Theorem B}
\newtheorem*{theoremC}{Theorem C}
\theoremstyle{definition}

\newtheorem{example}[theorem]{Example}
\newtheorem{remark}[theorem]{Remark}

\DeclareMathOperator{\rk}{rank}
\DeclareMathOperator{\htop}{ht}
\DeclareMathOperator{\Min}{Min}
\DeclareMathOperator{\depth}{depth}
\DeclareMathOperator{\gp}{gp}
\newcommand{\cD}{\mathcal D}
\newcommand{\cE}{\mathcal E}
\newcommand{\cJ}{\mathcal J}
\newcommand{\cN}{\mathcal N}
\newcommand{\Z}{\mathbb Z}
\newcommand{\N}{\mathbb N}

\newcommand{\fa}{\mathfrak a}
\newcommand{\fb}{\mathfrak b}
\newcommand{\fm}{\mathfrak m}
\newcommand{\dm}{\diamond}
\numberwithin{equation}{section}

\title[Cohen--Macaulay join-meet ideals with one diamond]{Cohen--Macaulay join-meet ideals of modular lattices with one diamond}

\author[T.~Hibi]{Takayuki Hibi}
\address[Takayuki Hibi]
{Department of Pure and Applied Mathematics,
	Graduate School of Information Science and Technology,
	Osaka University,
	Suita, Osaka 565-0871, Japan}
\email{hibi@math.sci.osaka-u.ac.jp}

\author[F. Navarra]{Francesco Navarra}
\address[Francesco Navarra]{Sabanci University, Faculty of Engineering and Natural Sciences, Orta Mahalle, Tuzla 34956, Istanbul, Turkey}
\email{francesco.navarra@sabanciuniv.edu}



\thanks{The second author is supported by Scientific and Technological Research Council of Turkey T\"UB\.{I}TAK under the Grants 126F175; he is thankful to T\"UB\.{I}TAK for their support. He is also a member of GNSAGA Indam and he acknowledges their support.}

\begin{document}
	
	\begin{abstract}
		We show that the join-meet ring of a finite modular lattice $L$ with exactly one diamond is Cohen--Macaulay, over any field, if and only if the join-meet ideal $I_L$ is unmixed; by our previous work, this happens if and only if $\rk D=\rk L-1$ for every maximal closed distributive sublattice $D$ of $L$ through an atom of the diamond. When every atom of the diamond is alone in its fibre, we also compute the Hilbert series of the join-meet ring and characterize the Gorenstein property. Moreover, we show that, when $L$ is obtained by adding an atom to a square of a planar distributive lattice $\Gamma$, every square of $\Gamma$ gives a Cohen--Macaulay ring if and only if no two squares of $\Gamma$ share an edge. Along the way we show that the toric component of $I_L$ is normal.
	\end{abstract}
	
	\maketitle
	
	\section{Introduction}
	
	Two tools are commonly used to show that a ring defined by binomial relations is Cohen--Macaulay. If the ring is a normal affine semigroup ring, one can apply Hochster's theorem \cite{Ho}. If the defining ideal has a squarefree initial ideal, one can pass to the Gr\"obner degeneration, which has the same depth by a theorem of Conca and Varbaro \cite{CV}, and the problem becomes a question on a simplicial complex. Both tools apply to the rings introduced by Hibi \cite{H}. Given a field $K$ and a finite lattice $L$, consider the polynomial ring $S_L=K[x_a:a\in L]$, with one variable for each element of $L$, and the \emph{join-meet ideal} $I_L$ of $L$, generated by the binomials $x_ax_b-x_{a\wedge b}x_{a\vee b}$, one for each pair of incomparable elements $a,b\in L$; we call $K[L]=S_L/I_L$ the \emph{join-meet ring} of $L$. If $L$ is distributive, $K[L]$ is the \emph{Hibi ring} of $L$; it is a normal affine semigroup ring, and $I_L$ has a squarefree quadratic initial ideal \cite[Theorem 6.19 and Problem 6.10]{HHO}. Neither property survives when $L$ is modular but not distributive: $I_L$ is not even prime \cite[Theorem 6.21]{HHO}, and none of its initial ideals is squarefree \cite[Theorem 1.3]{EH}. In this paper we bypass both tools and compute depths directly, for the modular lattices which are closest to being distributive.
	
	These are the lattices with exactly one \emph{diamond}, that is, one interval of length two with at least three atoms; a finite modular lattice without diamonds is distributive \cite[Lemma 6.22]{HHO}. They were the subject of \cite{HN}, where we determined the minimal primes of $I_L$ and decided when $I_L$ is radical and when it is unmixed. The answer to the last question involves the set $\cD(L)$ of the maximal closed distributive sublattices of $L$ containing an atom of the diamond (Section~\ref{subsec:compl}): by \cite[Corollary C]{HN}, $I_L$ is unmixed if and only if every member of $\cD(L)$ has rank $\rk L-1$, and in this case $I_L$ is radical. Whether $K[L]$ is Cohen--Macaulay was left open in \cite{HN}. Unmixedness is a necessary condition, since a Cohen--Macaulay quotient of a polynomial ring is unmixed \cite[Theorem 2.1.2]{BH}. Our main result is that it is also sufficient.
	
	\begin{theoremA}
		Let $L$ be a finite modular lattice with exactly one diamond and $K$ any field. The following are equivalent:
		\begin{enumerate}
			\item[(a)] $K[L]$ is Cohen--Macaulay;
			\item[(b)] $I_L$ is unmixed;
			\item[(c)] $\rk D=\rk L-1$ for every $D\in\cD(L)$.
		\end{enumerate}
	\end{theoremA}
	
	The proof of Theorem A is a computation of depths along a chain of colon ideals. Let $[p,q]$ be the diamond of $L$; for an atom $c$ of the diamond, we call \emph{fibre} of $c$ the set of the elements $x\in L$ with $(x\vee p)\wedge q=c$. Under condition (c), the toric component of $K[L]$, which is a normal Cohen--Macaulay domain (Proposition~\ref{prop:normal}), is obtained from $K[L]$ by identifying the variables of the atoms (Lemma~\ref{lem:atom-differences}). We perform these identifications one at a time, and at each step we describe the colon ideal of the linear form that we factor out (Theorem~\ref{thm:successive-colons}). These colon ideals define quotients of the Hibi rings of the distributive sublattices of $L$ formed by the elements below $p$, the elements above $q$ and the fibre of a single atom: modulo the monomials through which two such sublattices interact, $K[L]$ is obtained by gluing these quotients along a common ring (Proposition~\ref{prop:sequence}). Condition (c) enters through Lemma~\ref{lem:faces}, which allows us to write the defining ideals of these quotients as intersections of ideals whose sums all define Hibi rings; this shows that they are Cohen--Macaulay (Proposition~\ref{prop:branch-depth}), and the depth lemma gives Theorem A. These steps are described in more detail in Section~\ref{sec:outline}, where we follow them on a lattice with eleven elements. The assumption that $L$ has only one diamond cannot be dropped: for the product of a diamond and a chain with two elements, which has two diamonds, $I_L$ is unmixed but $K[L]$ is not Cohen--Macaulay (Remark~\ref{rem:two-diamonds}).
	
	The same method gives more information. If some atom $z$ of the diamond is alone in its fibre, condition (c) only has to be checked on the members of $\cD(L)$ containing $z$ (Theorem~\ref{thm:singleton}). Under condition (c), the exact sequences used in the proof of Theorem A give the Hilbert series of $K[L]$ in terms of those of the toric component and of the quotients described above (Proposition~\ref{prop:series}). When every atom of the diamond is alone in its fibre, no rank condition is needed, and the Hilbert series and the Gorenstein property of $K[L]$ depend only on the number of atoms and on the elements of $L$ below $p$ and above $q$. We denote by $\operatorname{Hilb}_R(t)$ the Hilbert series of a graded $K$-algebra $R$, and we recall that a poset is \emph{pure} if all its maximal chains have the same length; the empty poset is pure.
	
	\begin{theoremB}
		Let $L$ be a finite modular lattice with exactly one diamond $[p,q]$, with $s$ atoms, and suppose that every atom $c$ of the diamond is alone in its fibre, that is, $(x\vee p)\wedge q=c$ only for $x=c$. Let $P$ and $Q$ be the sets of the elements of $L$ below $p$ and above $q$, respectively, which are distributive sublattices of $L$, and let $X$ and $Y$ be the posets of their join-irreducible elements. Then $K[L]$ is Cohen--Macaulay,
		\[
		\operatorname{Hilb}_{K[L]}(t)=(1+st+st^2+t^3)\operatorname{Hilb}_{K[P]}(t)\operatorname{Hilb}_{K[Q]}(t),
		\]
		and $K[L]$ is Gorenstein if and only if $X$ and $Y$ are pure.
	\end{theoremB}
	
	Theorem B is part of Proposition~\ref{prop:singleton-fibres}, which also shows that, if the diamond has three atoms, $K[L]$ is obtained from a polynomial ring over $K[P]\otimes_KK[Q]$ by factoring out a regular sequence of three quadrics. For instance, two lattices of rank six which differ only below $p$ give a Gorenstein ring and a Cohen--Macaulay ring which is not Gorenstein (Example~\ref{ex:singleton-purity}).
	
	The simplest lattices with one diamond are obtained from a distributive lattice by adding a new atom to a \emph{square}, that is, to an interval of length two with two atoms. For the planar distributive lattice $\Gamma$ of Example~\ref{ex:outline}, adding the new atom to each of its four squares gives, depending on the square, a join-meet ideal which is not radical, radical but not unmixed, or unmixed \cite[Example 8.5]{HN}; by Theorem A, $K[L]$ is Cohen--Macaulay in the last case, which is the lattice of Example~\ref{ex:outline}. This raises two questions: given $\Gamma$, is there always a square giving a Cohen--Macaulay ring? And for which $\Gamma$ do all squares give Cohen--Macaulay rings? The second part of the next theorem answers the first question in the negative, and the first part answers the second one.
	
	\begin{theoremC}
		Let $\Gamma$ be a planar distributive lattice. Then $K[L]$ is Cohen--Macaulay for every lattice $L$ obtained from $\Gamma$ by adding an atom to a square if and only if no two squares of $\Gamma$ share an edge, if and only if $\Gamma$ has no interval isomorphic to $C_2\times C_3$. If $\Gamma=C_2\times C_3$, then $K[L]$ is Cohen--Macaulay for no such $L$.
	\end{theoremC}
	
	Here $C_k$ is a chain with $k$ elements. We call a square \emph{isolated} if it shares no edge with another square. If the new atom is added to an isolated square, all the atoms of the diamond are alone in their fibres, and the positive part of Theorem C follows from Theorem B; moreover, if all the $d$ squares of $\Gamma$ are isolated, every such lattice gives a complete intersection of $d+2$ quadrics (Corollary~\ref{cor:planar-complete-intersection}).
	
	The paper is organized as follows. Section~\ref{sec:prelim} recalls the notation and the results of \cite{HN} that we need, together with some facts on Hibi rings and on depth; the notation is illustrated on a lattice with eighteen elements, in which no atom of the diamond is alone in its fibre, and we come back to this running example in the following sections. Section~\ref{sec:outline} describes the strategy of the proof of Theorem A. In Section~\ref{sec:components} we study the members of $\cD(L)$ through an atom, and in Section~\ref{sec:sequence} we describe $K[L]$ modulo the products $x_ux_w$ as a fibre product. Section~\ref{sec:depth} contains the proofs of Theorems A and B, together with Theorem~\ref{thm:singleton} and the Hilbert series. Theorem C is proved in Section~\ref{sec:planar}.
	
	\section{Preliminaries}\label{sec:prelim}
	
	In this section we fix the notation and collect the results that we need. Section~\ref{subsec:lattices} contains some basic facts on finite lattices, on Hibi rings and on closed sets. In Section~\ref{subsec:notation} we recall from \cite{HN} how a modular lattice with one diamond is described by a distributive lattice of labels, and we introduce two sets of elements, $P^\bullet$ and $Q^\bullet$, which play a central role in the proof of Theorem A; the notation is illustrated on the lattice of Figure~\ref{fig:small}, which is our running example. Section~\ref{subsec:compl} recalls the results of \cite{HN} on the minimal primes, the radicality and the unmixedness of $I_L$, and Section~\ref{subsec:depth} collects the facts on depth and on semigroup rings that we use.
	
	\subsection{Lattices, Hibi rings and closed sets}\label{subsec:lattices}\label{subsec:closed}\label{subsec:Jclosed}
	All posets and lattices are finite. Let $\Pi$ be a poset. A subset $A\subseteq\Pi$ is an \emph{order ideal} if $y\in A$ whenever $y\le x$ and $x\in A$, and a \emph{filter} if $\Pi\setminus A$ is an order ideal; $\cJ(\Pi)$ is the distributive lattice of the order ideals of $\Pi$, ordered by inclusion. The \emph{length} of a chain is its cardinality minus one, and the \emph{rank} of a poset is the largest length of a chain contained in it; so $\rk\cJ(\Pi)=|\Pi|$. If $Z\subseteq\Pi$, we consider $Z$ with the order induced by $\Pi$, and $\max Z$ and $\min Z$ are the sets of its maximal and minimal elements.
	
	In a lattice $L$ we write $\hat0$ and $\hat1$ for the least and the greatest element, and for $a\le b$ we denote by $[a,b]$ the interval of the elements $x$ with $a\le x\le b$. The sets of the elements below and above $a$ are the intervals $[\hat0,a]$ and $[a,\hat1]$, which we denote by ${\downarrow}a$ and ${\uparrow}a$, respectively. We write $a\lessdot b$, and say that $b$ covers $a$, if $a<b$ and $[a,b]=\{a,b\}$; in this case $[a,b]$ is a \emph{prime interval}. The \emph{atoms} of $[a,b]$ are the elements covering $a$. A lattice is \emph{modular} if $a\vee(x\wedge b)=(a\vee x)\wedge b$ whenever $a\le b$, and \emph{distributive} if $x\wedge(y\vee z)=(x\wedge y)\vee(x\wedge z)$ for all $x,y,z$. By Birkhoff's theorem \cite[Theorem~9.1.7]{HH11}, if $L$ is distributive and $\Pi$ is the poset of its join-irreducible elements, then $a\mapsto\{b\in\Pi:b\le a\}$ is an isomorphism of lattices from $L$ onto $\cJ(\Pi)$. A lattice is modular if and only if it has no sublattice isomorphic to the pentagon $N_5$ (Dedekind \cite{De}, see also \cite[Chapter V, Theorem 2]{B}), and a modular lattice is distributive if and only if it has no sublattice isomorphic to the diamond $M_3$ (Birkhoff \cite[Chapter IX, Theorem 2]{B}); see also \cite[Theorem 6.10]{HHO}. We call \emph{diamond} of $L$ an interval of length two with at least three atoms; a modular lattice with a diamond is not distributive, and conversely a finite modular lattice which is not distributive has a diamond \cite[Lemma 6.22]{HHO}.
	
	Let $K$ be a field. For a lattice $L$ we write $S_L$, $I_L$ and $K[L]=S_L/I_L$ as in the introduction. If $B$ is a distributive lattice, then $I_B$ is prime, the Hibi ring $K[B]$ is a normal Cohen--Macaulay domain of dimension $1+\rk B$, and the standard monomials $x_{b_1}\cdots x_{b_N}$ with $b_1\le\cdots\le b_N$ form a $K$-basis of it \cite{H}; see also \cite[Theorems 6.19 and 6.38, Corollary 6.20 and Problem 6.10]{HHO}. If $B=\cJ(\Pi)$, the map $x_A\mapsto t\prod_{h\in A}s_h$ identifies $K[B]$ with a subring of $K[t,s_h:h\in\Pi]$ \cite{H}, and we shall always use this identification.
	
	A nonempty set $W\subseteq L$ is \emph{closed} if, for all incomparable $a,b\in L$, we have $a,b\in W$ if and only if $a\wedge b,a\vee b\in W$; equivalently, every generator $x_ax_b-x_{a\wedge b}x_{a\vee b}$ of $I_L$ has either both monomials or none of them divisible by a variable $x_c$ with $c\notin W$ \cite[Proposition 2.4]{HN}. Closed sets are sublattices, every interval is closed, and so is every nonempty intersection of closed sets \cite[Proposition 2.4]{HN}; a closed subset of $L$ contained in a sublattice $T$ is closed in $T$, and a closed set containing a maximal chain of $L$ is equal to $L$ \cite[Lemma 3.4]{HN}.
	
	Let $\Pi$ be a poset, and let $\widehat\Pi=\Pi\cup\{\bot,\top\}$ be obtained by adding a least element $\bot$ and a greatest element $\top$. For $A\in\cJ(\Pi)$ and $h\in\widehat\Pi$ put $z_h(A)=1$ if $h\in A\cup\{\bot\}$ and $z_h(A)=0$ otherwise; so $z_h\ge z_k$ on $\cJ(\Pi)$ if $h<k$. By \cite[Lemma 3.8]{HN}, every closed subset $U$ of $\cJ(\Pi)$ is defined by equalities along covers, that is, there is a set $F$ of pairs $h\lessdot k$ of $\widehat\Pi$ such that $U$ consists of the $A\in\cJ(\Pi)$ with $z_h(A)=z_k(A)$ for all $(h,k)\in F$. Conversely, for a cover $h\lessdot k$ of $\widehat\Pi$ with $(h,k)\ne(\bot,\top)$, the set
	\[
	Z_{hk}=\{A\in\cJ(\Pi):z_h(A)=z_k(A)\}
	\]
	is a closed sublattice of $\cJ(\Pi)$ of rank $|\Pi|-1$ (see the proof of \cite[Lemma 3.8]{HN}). Finally, if $T$ is a sublattice of the Boolean lattice of the subsets of a set $H$, with $\emptyset,H\in T$ and $\rk T=|H|$, then $T=\cJ(\Pi)$ for a partial order $\Pi$ on $H$ \cite[Lemma 3.7]{HN}; in $\Pi$ we have $h\le k$ if and only if every member of $T$ containing $k$ contains $h$.
	
	\subsection{Lattices with one diamond}\label{subsec:notation}
	From now on, unless otherwise stated, $L$ is a finite modular lattice with exactly one diamond $[p,q]$, $A_\dm$ is the set of atoms of $[p,q]$, so that $|A_\dm|\ge3$, $n=|L|$, $r=\rk L$ and $S=S_L$. We put $P={\downarrow}p$ and $Q={\uparrow}q$. We recall the structure of $L$ described in \cite[Sections 4 and 7]{HN}.
	
	For prime intervals we write $[a,b]\nearrow[c,d]$, or $[c,d]\searrow[a,b]$, if $b\wedge c=a$ and $b\vee c=d$, and we call $[a,b]$ and $[c,d]$ \emph{projective} if they are connected by a sequence of such transpositions. These are the perspectivities and the projectivity of \cite[Section I.3.5]{G}, restricted to prime intervals; this is harmless, since perspective intervals of a modular lattice are isomorphic \cite[Theorem 348]{G}. Let $x\le y$ in $L$. By the Jordan--H\"older theorem \cite[Theorems 374 and 377]{G}, which applies because modular lattices are semimodular \cite[Theorem 350]{G}, any two maximal chains of $[x,y]$ have the same length, and their prime intervals correspond bijectively under projectivity. So $L$ is graded. Let $\cE$ be the set of projectivity classes of prime intervals of $L$ other than the class of the prime intervals of $[p,q]$; its elements are called \emph{labels}. Every maximal chain of $L$ contains exactly two prime intervals in the class of the diamond and exactly one in each class of $\cE$, so $|\cE|=r-2$ \cite[Lemma 4.1]{HN}. For $x\in L$, the \emph{level} of $x$ is the number of prime intervals in the class of the diamond on a maximal chain of ${\downarrow}x$, and $\beta(x)\subseteq\cE$ is the set of the labels occurring on such a chain; neither depends on the chain. Roughly speaking, going up along a maximal chain of $L$ one meets the class of the diamond twice and every label once; the level of $x$ counts how many times the class of the diamond is met below $x$, and $\beta(x)$ records the labels met below $x$. If $x\le y$, the length of $[x,y]$ is the difference of the levels of $y$ and $x$ plus $|\beta(y)\setminus\beta(x)|$, and $\beta(x\wedge y)=\beta(x)\cap\beta(y)$, $\beta(x\vee y)=\beta(x)\cup\beta(y)$ for all $x,y$ \cite[Lemma 4.3]{HN}. The level is $0$ on $P$, $2$ on $Q$ and $1$ on the other elements, and $\Delta=\beta(L)$ is equal to $\cJ(\Pi_\Delta)$ for a partial order $\Pi_\Delta$ on $\cE$ \cite[Lemmas 4.4 and 4.5]{HN}.
	
	We put $X=\beta(p)=\beta(q)$ \cite[Lemma 4.3(c)]{HN}, an order ideal of $\Pi_\Delta$, and $Y=\cE\setminus X$; so $r=|X|+|Y|+2$. The map $\rho(x)=(x\vee p)\wedge q$ is a lattice homomorphism from $L$ onto $[p,q]$, the map $(\rho,\beta):L\to[p,q]\times\Delta$ is injective, $\rho^{-1}(p)=P$ and $\rho^{-1}(q)=Q$ \cite[Lemmas 4.4 and 4.6]{HN}. In particular $\beta$ is injective on $P$ and on $Q$. Since $X$ is an order ideal of $\Pi_\Delta$, the order ideals of $X$ and the sets $X\cup B$ with $B\in\cJ(Y)$ belong to $\Delta$, and if $\beta(x)\subseteq X$, then $\beta(x\wedge p)=\beta(x)$; with the dual remark for $Q$, we get $\beta(P)=\cJ(X)$ and $\beta(Q)=\{X\cup B:B\in\cJ(Y)\}$, so that $P\cong\cJ(X)$ and $Q\cong\cJ(Y)$. For $c\in A_\dm$, the \emph{fibre} $F_c=\rho^{-1}(c)$ is an interval $[m_c,M_c]$ containing $c$, $\beta(m_c)\subseteq X\subseteq\beta(M_c)$, and $\beta(F_c)$ is the set of the $t\in\Delta$ with $\beta(m_c)\subseteq t\subseteq\beta(M_c)$ \cite[Lemma 4.6]{HN}. The elements of level one are the elements of the fibres. We put
	\[
	R_c=X\setminus\beta(m_c)\qquad\text{and}\qquad V_c=\beta(M_c)\setminus X .
	\]
	Thus $R_c$ is a filter of $X$ and $V_c$ is an order ideal of $Y$; the sets $R_c\cup V_c$, $c\in A_\dm$, are pairwise disjoint \cite[Lemma 4.6]{HN}, and $F_c=\{c\}$ if and only if $R_c\cup V_c=\emptyset$. In other words, the $\beta$-values of the elements of $F_c$ are obtained from $X$ by removing some labels of $R_c$ and adding some labels of $V_c$.
	
	The \emph{defect} of $x\in L$ is $\delta(x)=\beta(x)\mathbin{\triangle}X$, and we put $\delta^-(x)=\delta(x)\cap X$ and $\delta^+(x)=\delta(x)\cap Y$. So $\delta^-(x)$ consists of the labels of $X$ missing in $\beta(x)$, and $\delta^+(x)$ of the labels of $Y$ occurring in $\beta(x)$. An element $x$ is determined by $\rho(x)$ and $\delta(x)$, and we write $x=\langle\rho(x),\delta(x)\rangle$. The map $\delta^-$ turns meets into unions and joins into intersections, and $\delta^+$ does the opposite. The defects of the elements of $P$ are the filters of $X$, those of the elements of $Q$ are the order ideals of $Y$, and if $x\in F_c$, then $\delta^-(x)$ is a filter of $X$ contained in $R_c$ and $\delta^+(x)$ is an order ideal of $Y$ contained in $V_c$.
	
	A label has \emph{color} $c$ if it lies in $R_c\cup V_c$, that is, in the defect of $m_c$ or of $M_c$, and it is \emph{uncolored} if it has no color; a set $Z\subseteq\cE$ is \emph{bicolored} if all its elements have a color and at most two colors occur in $Z$ \cite[Section 7.1]{HN}. We put
	\[
	U_-=X\setminus\bigcup_{c\in A_\dm}R_c,\qquad U_+=Y\setminus\bigcup_{c\in A_\dm}V_c,\qquad H_-=\max U_-,\qquad H_+=\min U_+,
	\]
	so that $U_-$ and $U_+$ are the sets of uncolored labels, and
	\[
	P^\bullet=\{u\in P:\delta(u)\cap U_-=\emptyset\},\qquad Q^\bullet=\{w\in Q:\delta(w)\cap U_+=\emptyset\}.
	\]
	In words, $P^\bullet$ consists of the elements below $p$ whose defect contains only colored labels, and $Q^\bullet$ of the elements above $q$ with the same property; the reason for this definition is explained after Lemma~\ref{lem:HNfacts}. So $p\in P^\bullet$ and $q\in Q^\bullet$. Since $\delta(u)$ is a filter of $X$ for $u\in P$, and every element of $U_-$ lies below an element of $H_-$, we have $u\in P^\bullet$ if and only if $H_-\subseteq\beta(u)$; similarly, $w\in Q^\bullet$ if and only if $\beta(w)\cap H_+=\emptyset$. Moreover, since $\beta$ is a lattice homomorphism which is injective on $P$ and on $Q$, and $\bigcap_c\beta(m_c)=U_-$ and $\bigcup_c\beta(M_c)=X\cup(Y\setminus U_+)$, we have $P^\bullet=[\bigwedge_cm_c,p]$ and $Q^\bullet=[q,\bigvee_cM_c]$, where $c$ runs over $A_\dm$.
	
	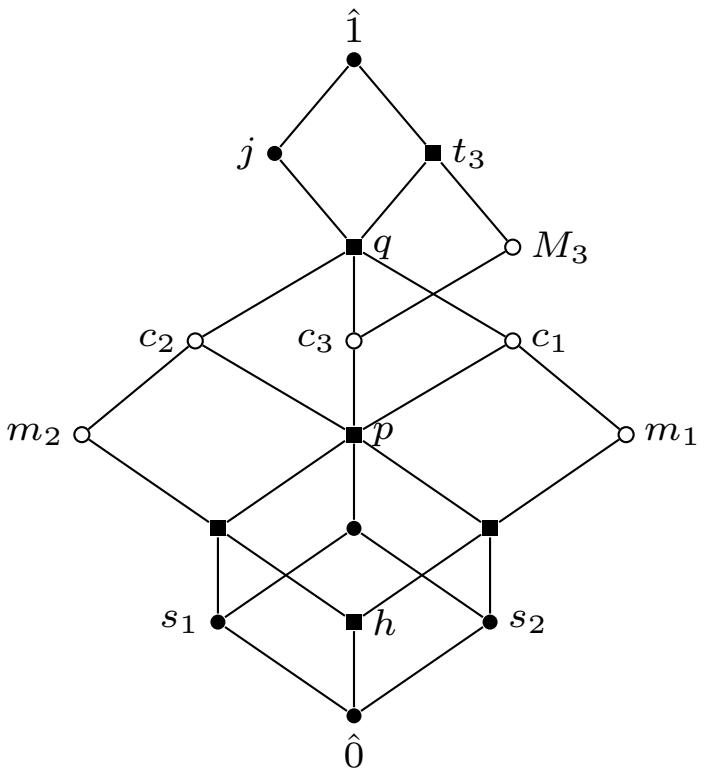
\begin{figure}[htbp]
		\centering
		\begin{tikzpicture}[x=0.75cm,y=0.62cm]
			\foreach \n/\x/\y/\l/\p in {o/0/0/\hat0/below,s1/-1.2/1/s_1/left,s2/1.2/1/s_2/right,qj/-0.7/6/j/left,t/0/7/\hat1/above} \node[dot,label={[lab]\p:$\l$}] (\n) at (\x,\y) {};
			\foreach \n/\x/\y/\l/\p in {h/0/1/h/right,p/0/3/p/right,q/0/5/q/right,qt/0.7/6/t_3/right} \node[sq,label={[lab]\p:$\l$}] (\n) at (\x,\y) {};
			\node[dot] (s12) at (0,2) {};
			\foreach \n/\x/\y in {hs1/-1.2/2,hs2/1.2/2} \node[sq] (\n) at (\x,\y) {};
			\foreach \n/\x/\y/\l/\p in {m2/-2.4/3/m_2/left,m1/2.4/3/m_1/right,c2/-1.4/4/c_2/left,c3/0/4/c_3/left,c1/1.4/4/c_1/right,M3/1.4/5/M_3/right} \node[wdot,label={[lab]\p:$\l$}] (\n) at (\x,\y) {};
			\foreach \s/\t in {o/s1,o/h,o/s2,s1/hs1,s1/s12,h/hs1,h/hs2,s2/s12,s2/hs2,hs1/p,s12/p,hs2/p,hs1/m2,hs2/m1,m2/c2,m1/c1,p/c1,p/c2,p/c3,c1/q,c2/q,c3/q,c3/M3,q/qj,q/qt,M3/qt,qj/t,qt/t} \draw (\s)--(\t);
		\end{tikzpicture}
		\caption{The running example. The fibres are white, and the elements of $P^\bullet$ and $Q^\bullet$ are squares.}\label{fig:small}
	\end{figure}
	
	We illustrate this notation on the lattice of Figure~\ref{fig:small}, which we use as a running example in Sections~\ref{sec:components} and~\ref{sec:depth}. Unlike the lattice of Example~\ref{ex:outline}, it has colored labels on both sides of the diamond, and no atom of the diamond is alone in its fibre.
	
	\begin{example}\label{ex:running}
		Let $L$ be the lattice of Figure~\ref{fig:small}, with $n=18$ and $r=7$. Its only diamond is $[p,q]$, with atoms $c_1,c_2,c_3$, and $\cE$ consists of five labels: $X=\{h,s_1,s_2\}$ and $Y=\{j,t_3\}$, both antichains, so that $P$ is a Boolean lattice of rank $3$ and $Q$ one of rank $2$; in Figure~\ref{fig:small}, the atoms of $L$ and the elements covering $q$ are named after the label they add. The fibres are $F_{c_1}=\{m_1,c_1\}$, $F_{c_2}=\{m_2,c_2\}$ and $F_{c_3}=\{c_3,M_3\}$, with $\beta(m_1)=\{h,s_2\}$, $\beta(m_2)=\{h,s_1\}$ and $\beta(M_3)=X\cup\{t_3\}$; so $R_{c_1}=\{s_1\}$, $R_{c_2}=\{s_2\}$, $V_{c_3}=\{t_3\}$, the other sets $R_c$ and $V_c$ are empty, and $m_1=\langle c_1,\{s_1\}\rangle$, $m_2=\langle c_2,\{s_2\}\rangle$, $M_3=\langle c_3,\{t_3\}\rangle$. The uncolored labels are $h$ and $j$, so $H_-=U_-=\{h\}$, $H_+=U_+=\{j\}$, $P^\bullet$ consists of the four elements $u\in P$ with $h\in\beta(u)$, and $Q^\bullet=\{q,\langle q,\{t_3\}\rangle\}$; they are drawn as squares in Figure~\ref{fig:small}. No atom of the diamond is alone in its fibre.
	\end{example}
	
	\subsection{Minimal primes, radicality and unmixedness}\label{subsec:compl}
	Here we summarize some results from \cite{HN} that will be useful in this paper. For a closed set $W$, let $P_W\subseteq S_L$ be the ideal generated by the variables $x_a$ with $a\notin W$ and by the saturation of the join-meet ideal of $W$ with respect to the product of its variables. It is a prime ideal containing $I_L$, and $x_a\in P_W$ if and only if $a\notin W$ \cite[Proposition 3.2]{HN}. If $W$ is distributive, Hibi's theorem gives $P_W=(x_a:a\notin W)+I_WS_L$, so that $S_L/P_W\cong K[W]$.
	
	A closed distributive sublattice of $L$ is \emph{maximal} if no other closed distributive sublattice of $L$ contains it. We denote by $\cD(L)$ the set of maximal closed distributive sublattices of $L$ containing an atom of the diamond, and by $\cN(L)$ the set of maximal closed distributive sublattices $W$ of $L$ with $W\cap[p,q]=\emptyset$ and $\rk W=r-1$ \cite[Definition 2.5]{HN}.
	
	\begin{theorem}[{\cite[Theorem A]{HN}}]\label{thm:HNA}
		We have
		\[
		\Min(I_L)=\{P_L\}\cup\{P_D:D\in\cD(L)\}\cup\{P_W:W\in\cN(L)\},
		\]
		$\htop P_L=\htop P_W=n-r$ for $W\in\cN(L)$, and $\htop P_D=n-1-\rk D$ for $D\in\cD(L)$. In particular $\dim K[L]=r$.
	\end{theorem}
	
	An atom $c\in A_\dm$ is \emph{complemented in its fibre} if $c\wedge c'=m_c$ and $c\vee c'=M_c$ for some $c'\in F_c$.
	
	\begin{theorem}[{\cite[Theorem B and Corollary C]{HN}}]\label{thm:HNBC}
		\begin{enumerate}
			\item[(a)] $I_L$ is radical if and only if every atom of the diamond is complemented in its fibre.
			\item[(b)] $I_L$ is unmixed if and only if all its minimal primes have the same height, if and only if $\rk D=r-1$ for every $D\in\cD(L)$. In this case $I_L$ is radical.
		\end{enumerate}
	\end{theorem}
	
	\begin{lemma}\label{lem:HNfacts}
		\begin{enumerate}
			\item[(a)] If $c\in A_\dm$ is complemented in its fibre, then $\langle c,A\cup B\rangle$ exists for every filter $A$ of $X$ contained in $R_c$ and every order ideal $B$ of $Y$ contained in $V_c$.
			\item[(b)] If $c\in A_\dm$ is not complemented in its fibre, then for every $b\in A_\dm\setminus\{c\}$ there is $D\in\cD(L)$ with $b\in D$ and $\rk D\le r-2$.
			\item[(c)] Let $a\in A_\dm$, and let $y\lessdot a\lessdot z$ with $y\ne p$, $z\ne q$ and $[y,z]=\{y,a,z\}$. Then $a$ is not complemented in its fibre.
			\item[(d)] Let $u\in P$ and $w\in Q$. If $x,y$ are incomparable, $x\wedge y=u$ and $x\vee y=w$, then $x$ and $y$ lie in the fibres of two distinct atoms and $\delta(u)\cup\delta(w)$ is bicolored. Conversely, if every atom of the diamond is complemented in its fibre and $\delta(u)\cup\delta(w)$ is bicolored, then $u$ and $w$ are the meet and the join of two incomparable elements lying in the fibres of two distinct atoms.
			\item[(e)] Let $c\in A_\dm$, $X'\subseteq X\setminus R_c$ and $Y'\subseteq Y\setminus V_c$, and suppose that $X'\cup Y'$ is not bicolored. Then $\{x\in P:\delta(x)\supseteq X'\}\cup F_c\cup\{x\in Q:\delta(x)\supseteq Y'\}$ is a closed distributive subset of $L$.
		\end{enumerate}
	\end{lemma}
	
	\begin{proof}
		(a) By \cite[Lemma 6.1]{HN}, $s\cup(t\setminus X)\in\Delta$ whenever $s,t\in\Delta$ and $\beta(m_c)\subseteq s\subseteq X\subseteq t\subseteq\beta(M_c)$. Take $s=X\setminus A$ and $t=X\cup B$; then $s\cup(t\setminus X)$ lies in $\beta(F_c)$, and the corresponding element of $F_c$ has defect $A\cup B$. Parts (b), (c), (d) and (e) are \cite[Proposition 6.2]{HN}, \cite[Corollary 6.3]{HN}, \cite[Lemma 7.3]{HN} and \cite[Lemma 7.6]{HN}.
	\end{proof}
	
	If $x$ and $y$ lie in the fibres of two distinct atoms, then $\rho(x)$ and $\rho(y)$ are incomparable, so $x$ and $y$ are incomparable, $x\wedge y\in P$ and $x\vee y\in Q$; by Lemma~\ref{lem:HNfacts}(d), $x\wedge y\in P^\bullet$ and $x\vee y\in Q^\bullet$. This is why the sets $P^\bullet$ and $Q^\bullet$ appear in the proof of Theorem A. In the lattice of Example~\ref{ex:running}, each atom of the diamond is complemented in its fibre, which is a chain of two elements, so $I_L$ is radical by Theorem~\ref{thm:HNBC}(a).
	
	\subsection{Depth and semigroup rings}\label{subsec:depth}
	All the rings in this paper are finitely generated $K$-algebras $H=\bigoplus_{i\ge0}H_i$ graded by $\N$, with $H_0=K$, and all the modules are finitely generated and graded; for instance, $S$, $K[L]$ and the Hibi rings are graded by the degree of the monomials. We denote by $\fm_H=\bigoplus_{i>0}H_i$ the graded maximal ideal of $H$. For a module $M\ne0$, $\dim M$ is the Krull dimension of $H/\operatorname{Ann}_HM$, and $\depth M$ is the length of a maximal $M$-sequence contained in $\fm_H$. All such sequences have the same length \cite[Theorem 1.2.5]{BH}, they may be chosen of homogeneous elements \cite[Proposition 1.5.11]{BH}, and $\depth M=\depth M_{\fm_H}$ \cite[Proposition 1.5.15(e)]{BH}. Since also $\dim M=\dim M_{\fm_H}$, as follows from \cite[Theorem 1.5.8(a)]{BH}, one has $\depth M\le\dim M$ \cite[Proposition 1.2.12]{BH}. The module $M$ is \emph{Cohen--Macaulay} if $\depth M=\dim M$, and \emph{maximal Cohen--Macaulay} if $\depth M=\dim H$; the ring $H$ is Cohen--Macaulay if it is a Cohen--Macaulay module over itself. By the equalities above, $M$ is Cohen--Macaulay if and only if $M_{\fm_H}$ is a Cohen--Macaulay module over the local ring $H_{\fm_H}$ in the sense of \cite[Definition 2.1.1]{BH}, and this is equivalent to $M_{\mathfrak n}$ being Cohen--Macaulay for every maximal ideal $\mathfrak n$ of $H$ \cite[Exercise 2.1.27(c)]{BH}. We shall use the following standard facts.
	\begin{enumerate}
		\item[(D1)] For a module $M\ne0$, $\depth M$ is the least integer $i$ with $H^i_{\fm_H}(M)\ne0$ (note that $\fm_HM\ne M$, by Nakayama's lemma for graded modules), where $H^i_{\fm_H}(-)$ denotes local cohomology with respect to $\fm_H$ \cite[Theorem 6.2.7]{BS}.
		\item[(D2)] Let $H\to H'$ be a homomorphism of graded $K$-algebras such that $H'$ is a finitely generated $H$-module. Then $H'/\fm_HH'$ is a finite-dimensional graded $K$-algebra, so its elements of positive degree are nilpotent, and $\fm_HH'$ has radical $\fm_{H'}$. For every $H'$-module $M$, the independence theorem \cite[Theorem 4.2.1]{BS} gives $H^i_{\fm_H}(M)\cong H^i_{\fm_HH'}(M)$, and the latter is equal to $H^i_{\fm_{H'}}(M)$, since local cohomology only depends on the radical of the ideal \cite[Remark 1.2.3]{BS}; hence $\depth_HM=\depth_{H'}M$ by (D1). This applies in particular to $H'=H/I$ for a homogeneous ideal $I$, so the depth of a module over a quotient of $S$ is the same over $S$ and over that quotient, and we shall not distinguish between them.
		\item[(D3)] (Depth lemma) If $0\to U\to M\to N\to0$ is an exact sequence of modules, then $\depth M\ge\min\{\depth U,\depth N\}$, $\depth U\ge\min\{\depth M,\depth N+1\}$ and $\depth N\ge\min\{\depth U-1,\depth M\}$ \cite[Proposition 1.2.9]{BH}. Moreover, if $x\in\fm_H$ is homogeneous and $M$-regular, then $\depth M/xM=\depth M-1$ \cite[Proposition 1.2.10(d)]{BH}.
		\item[(D4)] Let $A$ and $B$ be graded $K$-algebras as above, and let $T=A\otimes_KB$, graded by the total degree. Since $A/\fm_A=K$, the localized map $A_{\fm_A}\to T_{\fm_T}$ is flat and local, with closed fibre $B_{\fm_B}$; so $\depth T=\depth A+\depth B$ by \cite[Propositions 1.2.16(a) and 1.5.15(e)]{BH}. As $\dim T=\dim A+\dim B$, as one sees from the Hilbert series, $T$ is Cohen--Macaulay if $A$ and $B$ are. In this case the Cohen--Macaulay type of $T$, that is, the type of $T_{\fm_T}$ in the sense of \cite[Definition 1.2.15]{BH}, is the product of the types of $A$ and $B$ \cite[Proposition 1.2.16(b)]{BH}.
	\end{enumerate}
	
	An \emph{affine semigroup} is a finitely generated subsemigroup $M$ of some $\Z^\ell$ containing $0$. We denote by $\gp(M)$ the subgroup of $\Z^\ell$ generated by $M$, and by $K[M]$ the semigroup ring of $M$, which has a $K$-basis of monomials $\chi^g$, $g\in M$, with $\chi^g\chi^{g'}=\chi^{g+g'}$; its dimension is the rank of $\gp(M)$ \cite[Section 6.1]{BH}. The semigroup $M$ is \emph{normal} if $g\in M$ whenever $g\in\gp(M)$ and $kg\in M$ for some integer $k\ge1$. The semigroup $M$ is normal if and only if the domain $K[M]$ is normal \cite[Theorem 6.1.4]{BH}, and in this case $K[M]$ is Cohen--Macaulay by Hochster's theorem \cite{Ho}; see also \cite[Theorem 6.3.5(a)]{BH}.
	
	\section{The strategy of the proof}\label{sec:outline}
	
	In this section we describe the steps of the proof of Theorem A, and we follow them on a lattice with eleven elements. Let $c_1,\dots,c_s$ be the atoms of the diamond. For an atom $c$, the set $B_c=P\cup F_c\cup Q$ is a distributive sublattice of $L$ of rank $r$ (Lemma~\ref{lem:Bc}), and we put
	\[
	H_c=K[B_c]/J_c\qquad\text{and}\qquad C=K[P\cup Q]/J_0,
	\]
	where $J_c$ and $J_0$ are the ideals generated by the products $x_ux_w$ with $u\in P^\bullet$ and $w\in Q^\bullet$. Setting to zero the variables of the fibre of $c$, we obtain $C$ from $H_c$. The products $x_ux_w$ are the points where the fibres of distinct atoms interact: if $x$ and $y$ lie in the fibres of two distinct atoms, then $x\wedge y\in P^\bullet$ and $x\vee y\in Q^\bullet$ (Section~\ref{subsec:compl}). Accordingly, modulo these products, $K[L]$ is the fibre product $H_{c_1}\times_C\cdots\times_CH_{c_s}$, that is, the ring of the tuples $(h_1,\dots,h_s)$ with $h_i\in H_{c_i}$ and with the same image in $C$ (Proposition~\ref{prop:sequence}).
	
	The toric component $G=S/P_L$ of $K[L]$ is a normal Cohen--Macaulay domain (Proposition~\ref{prop:normal}), and under condition (c) it is obtained from $K[L]$ by identifying the variables of all the atoms with $x_{c_s}$ (Lemma~\ref{lem:atom-differences}). We make these identifications one at a time: first $x_{c_1}$ with $x_{c_s}$, then $x_{c_2}$ with $x_{c_s}$, and so on. Thus we put $\ell_i=x_{c_i}-x_{c_s}$ for $1\le i<s$, and multiplication by $\ell_1,\ell_2,\dots,\ell_{s-1}$, in this order, gives the exact sequences
	\begin{equation}\label{eq:colon-sequence}
		\begin{aligned}
			&0\to S/(I_L:\ell_1)\xrightarrow{\ \ell_1\ }S/I_L\to S/(I_L,\ell_1)\to0,\\
			&0\to S/((I_L,\ell_1):\ell_2)\xrightarrow{\ \ell_2\ }S/(I_L,\ell_1)\to S/(I_L,\ell_1,\ell_2)\to0,\\
			&\qquad\qquad\vdots\\
			&0\to S/((I_L,\ell_1,\dots,\ell_{s-2}):\ell_{s-1})\xrightarrow{\ \ell_{s-1}\ }S/(I_L,\ell_1,\dots,\ell_{s-2})\to S/(I_L,\ell_1,\dots,\ell_{s-1})\to0,
		\end{aligned}
	\end{equation}
	in which the first maps raise degrees by one. The middle term of the first sequence is $K[L]$, and the last term of the last one is $G$. We write $I^{(i)}=(I_L,\ell_1,\dots,\ell_i)$ for $0\le i<s$, so that the $i$-th sequence starts with $S/(I^{(i-1)}:\ell_i)$. The main step is the identification of these colon rings (Theorem~\ref{thm:successive-colons}):
	\[
	S/(I_L:\ell_1)\cong H_{c_1}\times_CH_{c_s}\qquad\text{and}\qquad S/(I^{(i-1)}:\ell_i)\cong H_{c_i}\quad\text{for }2\le i<s.
	\]
	Roughly speaking, an element killed by $\ell_1=x_{c_1}-x_{c_s}$ must vanish on the pieces of $c_1$ and of $c_s$, so the first colon ring remembers these two pieces; at the following steps the piece of $c_s$ has already been taken into account, and only the piece of $c_i$ remains.
	The rings $H_c$ are Cohen--Macaulay of dimension $r$, and $C$ is Cohen--Macaulay of dimension $r-1$ (Proposition~\ref{prop:branch-depth}), since their defining ideals are intersections of ideals of a Hibi ring all of whose sums define Hibi rings of smaller lattices; this is where condition (c) is used, through Lemma~\ref{lem:faces}. Starting from $G$ and going back along \eqref{eq:colon-sequence}, the depth lemma shows that every ring $S/I^{(i)}$, and in particular $K[L]$, is Cohen--Macaulay.
	
	\begin{figure}[htbp]
		\centering
		\begin{tikzpicture}[x=0.5cm,y=0.47cm]
			\foreach \s/\pan/\blk/\wht/\lbl in {0/(a) $L$/{f,g,h,z}/{}/{f,g,h,z},3.9/(b) $B_g$/{g}/{f,h,z}/{g},7.6/(c) $B_h$/{f,h}/{g,z}/{f,h},11.3/(d) $B_z$/{z}/{f,g,h}/{z}}{
				\begin{scope}[xshift=\s cm]
					\foreach \n/\x/\y in {o/0/0,a/1/1,b/-1/1,c/0/2,d/-2/2,e/-1/3,f/-3/3,h/-2/4,z/-1/4,g/0/4,i/-1/5} \coordinate (\n) at (\x,\y);
					\foreach \u/\v in {o/a,o/b,a/c,b/c,b/d,c/e,d/e,d/f,e/g,e/h,f/h,g/i,h/i,e/z,z/i} \draw (\u)--(\v);
					\node[lab] at (-1,-1.1) {\pan};
			\end{scope}}
			\foreach \n/\x/\y/\p in {o/0/0/below,a/1/1/right,b/-1/1/left,c/0/2/right} \node[dot,label={[lab]\p:$\n$}] at (\x,\y) {};
			\foreach \n/\x/\y/\p in {d/-2/2/left,e/-1/3/right,i/-1/5/above} \node[sq,label={[lab]\p:$\n$}] at (\x,\y) {};
			\foreach \n/\x/\y/\p in {f/-3/3/left,h/-2/4/left,z/-1/4/right,g/0/4/right} \node[wdot,label={[lab]\p:$\n$}] at (\x,\y) {};
			\foreach \s/\blk/\wht in {3.9/g/{f,h,z},7.6/{f,h}/{g,z},11.3/z/{f,g,h}}{
				\begin{scope}[xshift=\s cm]
					\foreach \n/\x/\y in {o/0/0,a/1/1,b/-1/1,c/0/2,d/-2/2,e/-1/3,f/-3/3,h/-2/4,z/-1/4,g/0/4,i/-1/5} \coordinate (\n) at (\x,\y);
					\foreach \n in {o,a,b,c,d,e,i} \node[dot] at (\n) {};
					\foreach \n in \blk \node[dot,label={[lab]left:$\n$}] at (\n) {};
					\foreach \n in \wht \node[wdot] at (\n) {};
					\node[lab,below=2pt] at (e) {$e$};
					\node[lab,above=1.5pt] at (i) {$i$};
			\end{scope}}
		\end{tikzpicture}
		\caption{(a) The lattice $L$ of Example~\ref{ex:outline}, drawn as in Figure~\ref{fig:small}. (b)--(d) The sublattices $B_g$, $B_h$ and $B_z$, in black.}\label{fig:outline}
	\end{figure}
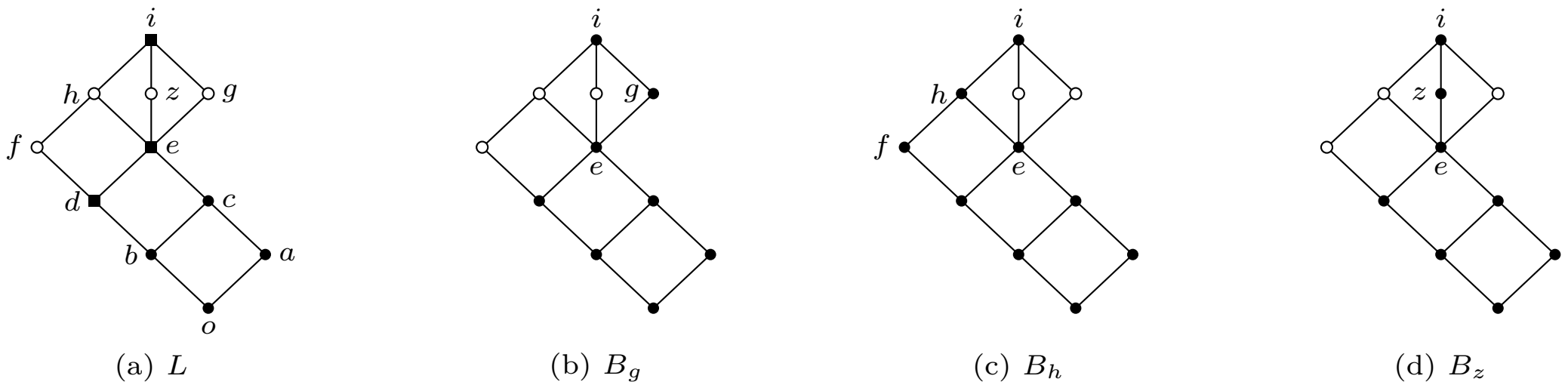
	
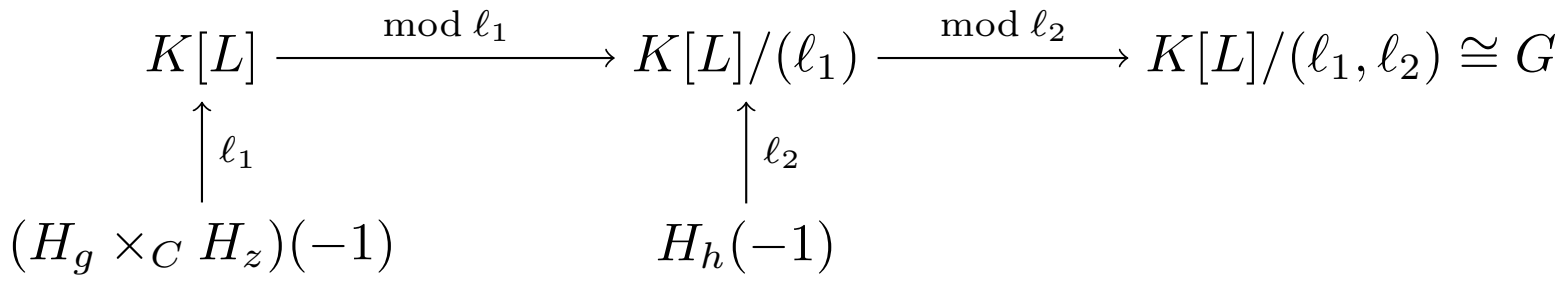
\begin{figure}[htbp]
		\centering
		\begin{tikzpicture}[x=1cm,y=1cm, every node/.style={inner sep=3pt}]
			\node (r) at (0,0) {$K[L]$};
			\node (r1) at (3.6,0) {$K[L]/(\ell_1)$};
			\node (g) at (7.6,0) {$K[L]/(\ell_1,\ell_2)\cong G$};
			\node (k1) at (0,-1.25) {$(H_g\times_CH_z)(-1)$};
			\node (k2) at (3.6,-1.25) {$H_h(-1)$};
			\draw[->] (r)--node[above,font=\scriptsize] {$\bmod\,\ell_1$} (r1);
			\draw[->] (r1)--node[above,font=\scriptsize] {$\bmod\,\ell_2$} (g);
			\draw[->] (k1)--node[right,font=\scriptsize] {$\ell_1$} (r);
			\draw[->] (k2)--node[right,font=\scriptsize] {$\ell_2$} (r1);
		\end{tikzpicture}
		\caption{The exact sequences of Example~\ref{ex:outline}.}\label{fig:colon-filtration}
	\end{figure}

	\begin{example}\label{ex:outline}
		Let $L$ be the lattice of Figure~\ref{fig:outline}(a), which is obtained from the distributive lattice $\Gamma=L\setminus\{z\}$ by adding a new element $z$ with $e\lessdot z\lessdot i$. The only diamond of $L$ is $[e,i]$, with atoms $g$, $h$ and $z$, and $r=5$. We follow the proof of Theorem A on this lattice. Since $i=\hat1$, the fibre of an atom $c$ consists of the elements $x$ with $x\vee e=c$: the fibres of $g$ and $z$ are singletons, and $F_h=\{f,h\}$. Moreover $P=\{o,a,b,c,d,e\}$ and $Q=\{i\}$, and since $g\wedge f\wedge z=d$, we have $P^\bullet=\{d,e\}$ and $Q^\bullet=\{i\}$ by Section~\ref{subsec:notation}. Denoting each variable by the corresponding element, $I_L$ is generated by the binomials
		\[
		\begin{array}{lll}
			ab-oc,& ad-oe,& cd-be,\\
			af-oh,& cf-bh,& ef-dh,\\
			fg-di,& fz-di,& gh-ei,\quad gz-ei,\quad hz-ei.
		\end{array}
		\]
		The first three generate $I_P$, and the first six generate $I_{B_h}$, where $B_h=P\cup\{f,h,i\}$. The last five come from pairs of elements in the fibres of distinct atoms, and modulo $(di,ei)$ they become the monomials $fg$, $fz$, $gh$, $gz$ and $hz$. Here $J_c=J_0=(di,ei)$, so that $H_c=K[B_c]/(di,ei)$, with $B_g=P\cup\{g,i\}$ and $B_z=P\cup\{z,i\}$ (Figure~\ref{fig:outline}(b)--(d)), and $C=K[P\cup\{i\}]/(di,ei)$. Here $s=3$, and we order the atoms as $c_1=g$, $c_2=h$ and $c_3=z$; so we first identify $g$ with $z$, and then $h$ with $z$, that is, $\ell_1=g-z$ and $\ell_2=h-z$. The sequences \eqref{eq:colon-sequence} are
		\[
		\begin{aligned}
			&0\to S/(I_L:(g-z))\xrightarrow{\ g-z\ }K[L]\to S/(I_L,g-z)\to0,\\
			&0\to S/((I_L,g-z):(h-z))\xrightarrow{\ h-z\ }S/(I_L,g-z)\to S/(I_L,g-z,h-z)\to0,
		\end{aligned}
		\]
		and a direct computation gives
		\[
		I_L:(g-z)=I_P+(f,h,gz,di,ei),\qquad(I_L,g-z):(h-z)=I_{B_h}+(g,z,di,ei),\qquad(I_L,g-z,h-z)=P_L.
		\]
		For instance, $f$ and $h$ lie in the first colon ideal, since $f(g-z)=(fg-di)-(fz-di)$ and $h(g-z)=(gh-ei)-(hz-ei)$, and $g$ lies in the second one, since $g(h-z)=(gh-ei)-(gz-ei)$. Hence $S/(I_L:(g-z))=K[P][g,z,i]/(gz,di,ei)\cong H_g\times_CH_z$, $S/((I_L,g-z):(h-z))\cong H_h$ and $S/(I_L,g-z,h-z)=G$; see Figure~\ref{fig:colon-filtration}. In $K[B_c]$ we have $(di,ei)=(d,e)\cap(i)$, and the quotients of $K[B_c]$ by $(d,e)$, by $(i)$ and by $(d,e,i)$ are Hibi rings of sublattices of $B_c$, of dimensions $5$, $5$ and $4$. The exact sequence
		\[
		0\longrightarrow H_c\longrightarrow K[B_c]/(d,e)\oplus K[B_c]/(i)\longrightarrow K[B_c]/(d,e,i)\longrightarrow0
		\]
		and the depth lemma show that $H_c$ is Cohen--Macaulay of dimension $5$, and in the same way $C$ is Cohen--Macaulay of dimension $4$. Hence $H_g\times_CH_z$, which is the kernel of the map $H_g\oplus H_z\to C$ given by the difference of the residues, has depth $5$, and the two sequences \eqref{eq:colon-sequence} give $\depth K[L]=5$.
	\end{example}
	
	\section{The components through an atom}\label{sec:components}
	
	In this section we study, for an atom $c$ of the diamond, the distributive sublattice of $L$ formed by $P$, $Q$ and the fibre of $c$, which contains every member of $\cD(L)$ through $c$. The main result is Lemma~\ref{lem:faces}, where the rank condition of Theorem A is translated into a property of the sets $P^\bullet$ and $Q^\bullet$.
	
	For $c\in A_\dm$ we have $B_c=\rho^{-1}(\{p,c,q\})=P\cup F_c\cup Q$. In the next lemma $\lambda$ and $\mu$ are two new symbols, and for $x\in B_c$ we put
	\[
	\gamma_c(x)=\beta(x)\cup\{\lambda:\rho(x)\ge c\}\cup\{\mu:\rho(x)=q\}\subseteq\cE\sqcup\{\lambda,\mu\}.
	\]
	
	\begin{lemma}\label{lem:Bc}
		Let $c\in A_\dm$.
		\begin{enumerate}
			\item[(a)] Every closed distributive subset of $L$ containing $c$ is contained in $B_c$.
			\item[(b)] $B_c$ is a distributive sublattice of $L$ of rank $r$, and $\gamma_c$ is an isomorphism of $B_c$ onto $\cJ(\Pi_c)$ for a partial order $\Pi_c$ on $\cE\sqcup\{\lambda,\mu\}$, in which $\lambda<\mu$. If $e<f$ in $\Pi_\Delta$, then $e<f$ in $\Pi_c$. The elements of $\Pi_c$ smaller than $\lambda$ are those of $X\setminus R_c$, and the elements greater than $\mu$ are those of $Y\setminus V_c$.
		\end{enumerate}
	\end{lemma}
	
	\begin{proof}
		(a) Let $D$ be closed and distributive, $c\in D$, and suppose that $x\in D\cap F_d$ for some atom $d\ne c$. Choose an atom $e\notin\{c,d\}$. The pairs $x,c$ and $x,e$ are incomparable, and by the injectivity of $(\rho,\beta)$ they have the same meet and the same join, since $\beta(c)=\beta(e)=X$. As $D$ is closed, $x\wedge c,x\vee c\in D$, and then $e\in D$. So $D$ contains two atoms of the diamond, which is impossible for a closed distributive set \cite[Lemma 4.2(b)]{HN}.
		
		(b) Since $\rho$ is a homomorphism and $\{p,c,q\}$ is a chain, $B_c$ is a sublattice of $L$, and $(\rho,\beta)$ embeds it into $\{p,c,q\}\times\Delta$; so $B_c$ is distributive. It contains a maximal chain of $L$ through $p\lessdot c\lessdot q$, so $\rk B_c=r=|\cE|+2$. Identifying the chain $\{p,c,q\}$ with $\emptyset\subset\{\lambda\}\subset\{\lambda,\mu\}$, the embedding becomes $\gamma_c$, an injective lattice homomorphism into the Boolean lattice of the subsets of $\cE\sqcup\{\lambda,\mu\}$, whose image contains $\gamma_c(\hat0)=\emptyset$ and $\gamma_c(\hat1)=\cE\sqcup\{\lambda,\mu\}$. By Section~\ref{subsec:Jclosed}, $\gamma_c(B_c)=\cJ(\Pi_c)$ for a partial order $\Pi_c$. The members of $\gamma_c(B_c)$ containing $\mu$ are the images of the elements of $Q$, which contain $\lambda$, so $\lambda<\mu$. If $e<f$ in $\Pi_\Delta$, then $e<f$ in $\Pi_c$, because $\gamma_c(x)\cap\cE=\beta(x)$ is an order ideal of $\Pi_\Delta$ for every $x$. The elements of $B_c$ whose image contains $\lambda$ form $F_c\cup Q$, whose least element is $m_c$; so the order ideal of $\Pi_c$ generated by $\lambda$ is $\gamma_c(m_c)=(X\setminus R_c)\cup\{\lambda\}$. Dually, the largest order ideal of $\Pi_c$ not containing $\mu$ is $\gamma_c(M_c)=X\cup V_c\cup\{\lambda\}$, so the elements greater than $\mu$ are those of $Y\setminus V_c$.
	\end{proof}
	
	In the proof of Theorem A it will be convenient to have uncolored labels on both sides of the diamond. We can always add them.
	
	\begin{lemma}\label{lem:bounds}
		Let $\widetilde L$ be obtained from $L$ by adding a new least element $0'$ and a new greatest element $1'$. Then $\widetilde L$ is a modular lattice with exactly one diamond $[p,q]$, $\rk\widetilde L=r+2$, $K[\widetilde L]\cong K[L][x_{0'},x_{1'}]$, and the members of $\cD(\widetilde L)$ are the sets $D\cup\{0',1'\}$ with $D\in\cD(L)$. The fibres of the atoms of the diamond are the same in $L$ and in $\widetilde L$, the label set of $\widetilde L$ is $\cE\sqcup\{e_0,e_1\}$, where $e_0$ is the least element of $\widetilde X=X\cup\{e_0\}$ and $e_1$ is the greatest element of $\widetilde Y=Y\cup\{e_1\}$, the labels $e_0$ and $e_1$ are uncolored, and the sets $R_c$ and $V_c$ do not change.
	\end{lemma}
	
	\begin{proof}
		Since $0'$ and $1'$ are comparable with every element, the incomparable pairs of $\widetilde L$ are those of $L$, with the same meets and joins. Hence $I_{\widetilde L}=I_LS_{\widetilde L}$, $\widetilde L$ is modular with the same diamonds as $L$, and a set $W\subseteq\widetilde L$ is closed if and only if $W\cap L$ is empty or closed in $L$. Adding $0'$ and $1'$ to a closed distributive set gives a closed distributive set, of rank two more; so the maximal closed distributive subsets of $\widetilde L$ containing an atom are the sets $D\cup\{0',1'\}$, $D\in\cD(L)$. The prime intervals $[0',\hat0]$ and $[\hat1,1']$ are projective only to themselves, and we call $e_0$ and $e_1$ their classes. Then $e_0\in\beta(x)$ for every $x\ne0'$ and $e_1\in\beta(x)$ only for $x=1'$; so $\beta(p)=X\cup\{e_0\}$, $e_0$ is the least element of $\Pi_{\widetilde\Delta}$, and dually $e_1$ is its greatest element. The map $\rho$ of $\widetilde L$ sends $0'$ to $p$ and $1'$ to $q$, so the fibres do not change, and since $e_0\in\beta(m_c)$ and $e_1\notin\beta(M_c)$, the sets $R_c$ and $V_c$ do not change either.
	\end{proof}
	
	Under condition (c) of Theorem A every atom of the diamond is complemented in its fibre, by Theorem~\ref{thm:HNBC}, and then the minimal primes indexed by $\cN(L)$ do not occur.
	
	\begin{lemma}\label{lem:noN}
		If every atom of the diamond is complemented in its fibre, then $\cN(L)=\emptyset$.
	\end{lemma}
	
	\begin{proof}
		Suppose that $W\in\cN(L)$. By \cite[Proposition 5.6]{HN}, $W=\beta^{-1}(\beta(W))$ and $\beta(W)$ is closed in $\Delta=\cJ(\Pi_\Delta)$; moreover $X\notin\beta(W)$, since $\beta^{-1}(X)=[p,q]$ \cite[Lemma 4.4(c)]{HN}. By Section~\ref{subsec:Jclosed}, $\beta(W)$ is contained in a set $Z_{hk}$, with $h\lessdot k$ in $\widehat\Pi_\Delta$, which does not contain $X$, and $\rk Z_{hk}=|\cE|-1=r-3$. Let $w_0<w_1<\cdots<w_{r-1}$ be a chain of $W$, which exists since $\rk W=r-1$. The sets $\beta(w_i)$ form a chain of $\beta(W)$, so $\beta$ is constant on at least two steps $w_{i-1}<w_i$; at such a step the level increases, by the length formula of Section~\ref{subsec:notation}. Since the level takes values in $\{0,1,2\}$, there are exactly two such steps, each of them increases the level by one, and the other steps do not change it. Hence $w_0\in P$, $w_{r-1}\in Q$, and the elements between the two steps have level one and lie in a single fibre $F_c$, as $\rho$ is order preserving. Let $x\in P$ and $y\in F_c$ be the elements of the first step, and $y'\in F_c$ and $w\in Q$ those of the second one, so that $\beta(x)=\beta(y)\subseteq X$ and $\beta(y')=\beta(w)\supseteq X$.
		
		The equality $z_h=z_k$ holds on $\beta(W)$ and fails at $X$. If $h=\bot$, then $k\notin X$, but $k\in\beta(w_0)\subseteq X$; if $k=\top$, then $h\in X\subseteq\beta(w_{r-1})$, which is also impossible. So $h,k\in\cE$, and since $X$ is an order ideal, $h\in X$ and $k\in Y$. As $k\notin\beta(y)$, we get $h\notin\beta(y)$, so $h\in R_c$; as $h\in\beta(y')$, we get $k\in\beta(y')$, so $k\in V_c$. But the complement of $c$ in its fibre is $\langle c,R_c\cup V_c\rangle$, and its $\beta$-value $(X\setminus R_c)\cup V_c$ contains $k$ and not $h$, although $h<k$ in $\Pi_\Delta$.
	\end{proof}
	
	The next lemma is where the rank condition of Theorem A enters the proof.
	
	\begin{lemma}\label{lem:faces}
		Let $c\in A_\dm$, and suppose that every $D\in\cD(L)$ containing $c$ has rank $r-1$.
		\begin{enumerate}
			\item[(a)] Every $D\in\cD(L)$ containing $c$ is disjoint from $P^\bullet$ or from $Q^\bullet$.
			\item[(b)] In $\Pi_c$ we have $h\lessdot\lambda$ for every $h\in H_-$ and $\mu\lessdot j$ for every $j\in H_+$.
			\item[(c)] If the hypothesis holds for every atom of the diamond, or if $F_c=\{c\}$, then $H_-\subseteq\max X$ and $H_+\subseteq\min Y$.
		\end{enumerate}
	\end{lemma}
	
	\begin{proof}
		(a) Let $D\in\cD(L)$ contain $c$. By Lemma~\ref{lem:Bc}(a), $D\subseteq B_c$, so $D$ is closed in $B_c$, and we identify $B_c$ with $\cJ(\Pi_c)$ through $\gamma_c$. Since $D$ is distributive, it does not contain both $p$ and $q$ \cite[Lemma 4.2(b)]{HN}; by duality we may suppose that $p\notin D$. By Section~\ref{subsec:Jclosed}, $D$ is defined by equalities $z_h=z_k$ along covers of $\widehat\Pi_c$, and one of them fails at $\gamma_c(p)=X$ and holds at $\gamma_c(c)=X\cup\{\lambda\}$; so it involves $\lambda$. It is not of the form $z_\lambda=z_k$ with $\lambda\lessdot k$, since $k\notin X\cup\{\lambda\}$ and the equality would fail at $c$. So it is $z_h=z_\lambda$ with $h\lessdot\lambda$ in $\widehat\Pi_c$, and $D\subseteq Z_{h\lambda}$. Both sets have rank $r-1$, so $D$ contains a maximal chain of $Z_{h\lambda}$, and since $D$ is closed in $Z_{h\lambda}$, we get $D=Z_{h\lambda}$ \cite[Lemma 3.4]{HN}.
		
		If $h=\bot$, then $D\cap P=\emptyset$. Otherwise $h\in X\setminus R_c$ by Lemma~\ref{lem:Bc}(b), and we claim that $h$ is uncolored. Suppose that $h\in R_s$ for an atom $s\ne c$. The element $m_s\wedge p=\langle p,R_s\rangle$ satisfies the equality, since it contains neither $h$ nor $\lambda$, and so does $q$, which contains both; so they lie in $D$. By the injectivity of $(\rho,\beta)$, they are the meet and the join of the incomparable elements $m_s$ and $c$, and since $D$ is closed, $m_s\in D$, against Lemma~\ref{lem:Bc}(a). So $h\in U_-$. For $u\in P^\bullet$ we have $h\notin\delta(u)$, that is, $h\in\beta(u)$, while $\lambda\notin\gamma_c(u)$; so $u\notin D$. If $q\notin D$, the dual argument gives $D=Z_{\mu j}$ with $\mu\lessdot j$, and either $D\cap Q=\emptyset$ or $j\in U_+$ and $D\cap Q^\bullet=\emptyset$.
		
		(b) Let $h\in H_-$. Since $h$ is uncolored, Lemma~\ref{lem:HNfacts}(e), with $X'=\{h\}$ and $Y'=\emptyset$, shows that $\{u\in P:h\notin\beta(u)\}\cup F_c\cup Q$ is a closed distributive set, and we let $D\in\cD(L)$ contain it. Then $q\in D$, so $p\notin D$, and by the proof of (a), $D=Z_{h'\lambda}$ with $h'\lessdot\lambda$; moreover $h'\ne\bot$ because $\hat0\in D\cap P$, so $h'\in U_-$. Every $u\in P$ with $h\notin\beta(u)$ lies in $D$, so $h'\notin\beta(u)$. Since $\beta(P)=\cJ(X)$, every order ideal of $X$ not containing $h$ does not contain $h'$, and applying this to the order ideal of $X$ generated by $h'$ we get $h\le h'$. As $h$ is maximal in $U_-$, $h=h'$, and $h\lessdot\lambda$. Dually, $\mu\lessdot j$ for $j\in H_+$.
		
		(c) Let $h\in H_-$, and suppose that $h<v$ for some $v\in X$. By the maximality of $h$ in $U_-$, the label $v$ has a color $s$. Let $c'$ be an atom different from $s$ for which the hypothesis holds; under the first assumption any $c'\ne s$ works, and under the second one $c'=c$ works, since $R_c=V_c=\emptyset$. By Lemma~\ref{lem:Bc}(b), $h<v<\lambda$ in $\Pi_{c'}$, against (b) applied to $c'$. So $H_-\subseteq\max X$, and dually $H_+\subseteq\min Y$.
	\end{proof}
	
	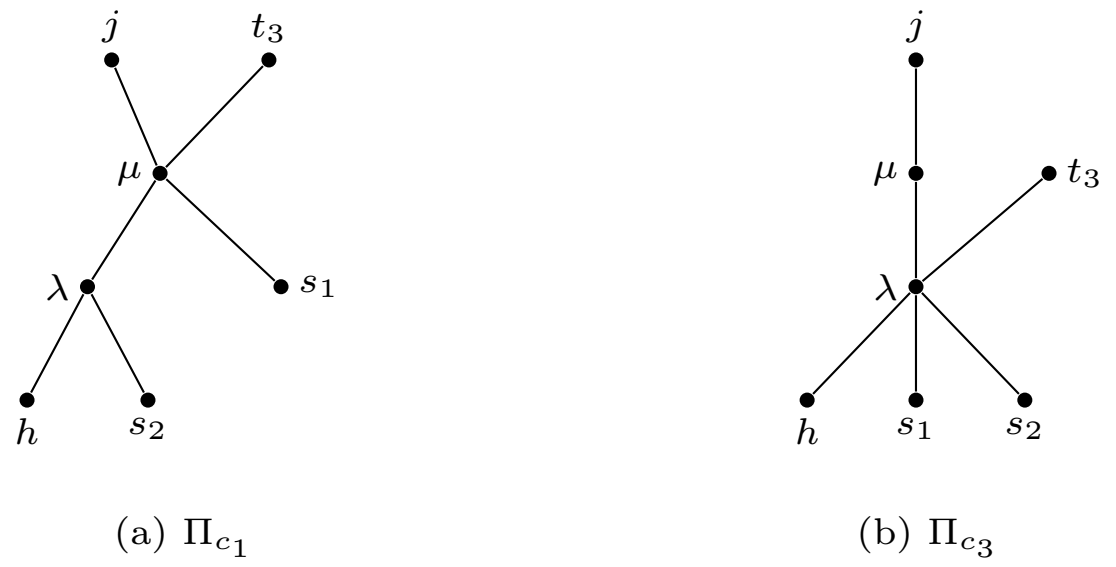
\begin{figure}[htbp]
		\centering
		\begin{tikzpicture}[x=0.8cm,y=0.75cm]
			\begin{scope}
				\foreach \n/\l/\x/\y/\p in {h/h/-1.1/0/below,s2/s_2/-0.1/0/below,l/\lambda/-0.6/1/left,s1/s_1/1/1/right,m/\mu/0/2/left,j/j/-0.4/3/above,t/t_3/0.9/3/above} \node[dot,label={[lab]\p:$\l$}] (A\n) at (\x,\y) {};
				\foreach \s/\t in {h/l,s2/l,l/m,s1/m,m/j,m/t} \draw (A\s)--(A\t);
				\node[lab] at (0.2,-1.2) {(a) $\Pi_{c_1}$};
			\end{scope}
			\begin{scope}[xshift=5cm]
				\foreach \n/\l/\x/\y/\p in {h/h/-0.9/0/below,s1/s_1/0/0/below,s2/s_2/0.9/0/below,l/\lambda/0/1/left,m/\mu/0/2/left,t/t_3/1.1/2/right,j/j/0/3/above} \node[dot,label={[lab]\p:$\l$}] (B\n) at (\x,\y) {};
				\foreach \s/\t in {h/l,s1/l,s2/l,l/m,l/t,m/j} \draw (B\s)--(B\t);
				\node[lab] at (0.1,-1.2) {(b) $\Pi_{c_3}$};
			\end{scope}
		\end{tikzpicture}
		\caption{The posets $\Pi_{c_1}$ and $\Pi_{c_3}$ of Example~\ref{ex:posets}.}\label{fig:posets}
	\end{figure}
	
	For the running example, the posets $\Pi_c$ and the members of $\cD(L)$ can be described explicitly, and they illustrate Lemmas~\ref{lem:Bc} and~\ref{lem:faces}.
	
	\begin{example}\label{ex:posets}
		Let $L$ be the lattice of Example~\ref{ex:running}. Since $X$ and $Y$ are antichains, Lemma~\ref{lem:Bc}(b) determines the posets $\Pi_c$; they are shown in Figure~\ref{fig:posets} for $c=c_1$ and $c=c_3$. For instance, in $\Pi_{c_1}$ the elements below $\lambda$ are $h$ and $s_2$, those above $\mu$ are $j$ and $t_3$, and $s_1$ lies below $\mu$ but not below $\lambda$, because the order ideals containing $\mu$ are the images of the elements of $Q$, which contain $X$, while $\gamma_{c_1}(m_1)=\{h,s_2,\lambda\}$. Dually, in $\Pi_{c_3}$ the label $t_3$ lies above $\lambda$ but not above $\mu$. In both posets $h\lessdot\lambda$ and $\mu\lessdot j$, in accordance with Lemma~\ref{lem:faces}(b), since $H_-=\{h\}$ and $H_+=\{j\}$. For $i=1,2,3$, Lemma~\ref{lem:HNfacts}(e) shows that
		\[
		D^-_i=\{u\in P:h\notin\beta(u)\}\cup F_{c_i}\cup Q\qquad\text{and}\qquad D^+_i=P\cup F_{c_i}\cup\{w\in Q:j\in\beta(w)\}
		\]
		are closed distributive sets; we show below that they are the six members of $\cD(L)$. As in the proof of Lemma~\ref{lem:faces}, $\gamma_{c_i}(D^-_i)=Z_{h\lambda}$ and $\gamma_{c_i}(D^+_i)=Z_{\mu j}$, so that all of them have rank $6=r-1$; for instance, $\hat0<\langle p,\{h,s_1\}\rangle<m_1<c_1<q<\langle q,\{j\}\rangle<\hat1$ is a maximal chain of $D^-_1$. Finally $D^-_i\cap P^\bullet=\emptyset$ and $D^+_i\cap Q^\bullet=\emptyset$, as stated in Lemma~\ref{lem:faces}(a).
		
		To see that there are no other members of $\cD(L)$, let $D$ be a closed distributive set containing $c_i$, and suppose that $D$ contains some $u\in P^\bullet$ and some $w\in Q^\bullet$. If $\delta(u)\cup\delta(w)$ is bicolored, Lemma~\ref{lem:HNfacts}(d) shows that $u$ and $w$ are the meet and the join of two elements in the fibres of two distinct atoms, and these elements lie in $D$, since $D$ is closed, against Lemma~\ref{lem:Bc}(a). Otherwise all three colors occur in $\delta(u)\cup\delta(w)$, which forces $\beta(u)=\{h\}$ and $\beta(w)=X\cup\{t_3\}$. For $i=1$, the element of $P$ with $\beta$-value $\{h,s_1\}$ and the element $m_1$ have meet $u$ and join $c_1$, so this element lies in $D$; it belongs to $P^\bullet$, and its defect $\{s_2\}$, together with $\delta(w)$, involves only two colors, so we are back in the first case. The case $i=2$ is symmetric. For $i=3$, the elements $q$ and $M_3$ have meet $c_3$ and join $w$, so $q\in D$, and $\delta(u)\cup\delta(q)$ involves only two colors. Hence $D$ is disjoint from $P^\bullet$ or from $Q^\bullet$, and since $D\subseteq B_{c_i}$ by Lemma~\ref{lem:Bc}(a), it is contained in $D^-_i$ or in $D^+_i$. These two sets are not contained in each other, as $q\in D^-_i\setminus D^+_i$ and $p\in D^+_i\setminus D^-_i$, so they are maximal, and they are the members of $\cD(L)$ through $c_i$.
	\end{example}
	
	\section{A fibre product}\label{sec:sequence}
	
	In this section we show that, modulo the products $x_ux_w$ with $u\in P^\bullet$ and $w\in Q^\bullet$, the ring $K[L]$ is obtained by gluing quotients of Hibi rings of distributive sublattices along a common quotient. This description is the main ingredient in the identification of the colon ideals in Section~\ref{sec:depth}.
	
	As in Section~\ref{sec:outline}, $G=S/P_L$ is the toric component of $K[L]$, and for $c\in A_\dm$ we put $A_c=K[B_c]$. We also put $T_0=K[P]\otimes_K K[Q]$, which is the Hibi ring of $P\cup Q$, as we show below. In each of the rings $K[L]$, $G$, $A_c$ and $T_0$ we consider the ideal generated by the products $x_ux_w$ with $u\in P^\bullet$ and $w\in Q^\bullet$, and we denote these ideals by $\fb$, $\fa$, $J_c$ and $J_0$, respectively. Finally, $H_c=A_c/J_c$ and $C=T_0/J_0$.
	
	Let $c\in A_\dm$. Since $\rho$ is a homomorphism and $\rho(B_c)$ is the chain $\{p,c,q\}$, for incomparable $x,y\in B_c$ the multisets $\{\rho(x),\rho(y)\}$ and $\{\rho(x\wedge y),\rho(x\vee y)\}$ coincide. Hence $I_{B_c}$ is homogeneous for the grading of $S_{B_c}$ in which $x_v$ has degree one if $v\in F_c$ and degree zero otherwise, and $A_c$ is graded accordingly. Its part of degree zero is the subring generated by the variables of $P\cup Q$. Since every element of $P$ is below every element of $Q$, the incomparable pairs of $P\cup Q$ lie in $P$ or in $Q$, and comparing standard monomials we see that this subring is isomorphic to $T_0$, which is the Hibi ring of the sublattice $P\cup Q$. The other homogeneous components span the ideal $K_c$ generated by the variables of $F_c$, so that $A_c=T_0\oplus K_c$ and $A_c/K_c\cong T_0$. Since $J_c=J_0A_c$ is homogeneous, we get $H_c=C\oplus K_c/J_0K_c$; we denote by $\pi_c:H_c\to C$ the projection, which is a surjective ring homomorphism, and by $\sigma_c:C\to H_c$ its section. For atoms $c_1,\dots,c_s$ we write $H_{c_1}\times_C\cdots\times_CH_{c_s}$ for the ring of the tuples $(h_1,\dots,h_s)\in\prod_iH_{c_i}$ with $\pi_{c_1}(h_1)=\cdots=\pi_{c_s}(h_s)$. Intuitively, it is obtained by gluing the rings $H_{c_i}$ along their common quotient $C$.
	
	\begin{proposition}\label{prop:sequence}
		Suppose that every atom of the diamond is complemented in its fibre and that $x_ux_w\in P_D$ for all $u\in P^\bullet$, $w\in Q^\bullet$ and $D\in\cD(L)$. Let $c_1,\dots,c_s$ be the atoms of the diamond. Then $\fb\cong\fa$ as $S$-modules and $K[L]/\fb\cong H_{c_1}\times_C\cdots\times_CH_{c_s}$. In particular there is an exact sequence of graded $S$-modules
		\[
		0\longrightarrow\fa\longrightarrow K[L]\longrightarrow H_{c_1}\times_C\cdots\times_CH_{c_s}\longrightarrow0 .
		\]
	\end{proposition}
	
	\begin{proof}
		By Theorem~\ref{thm:HNBC}(a), $K[L]$ is reduced, and by Lemma~\ref{lem:noN} and Theorem~\ref{thm:HNA} its minimal primes are $P_L/I_L$ and the primes $P_D/I_L$ with $D\in\cD(L)$. By hypothesis $\fb$ is contained in the latter ones, so $\fb\cap(P_L/I_L)$ is contained in every minimal prime of $K[L]$, and it is zero. Hence the projection $K[L]\to G$ maps $\fb$ isomorphically onto $\fa$.
		
		Fix $c\in A_\dm$, and let $\varphi_c:S\to A_c$ send $x_v$ to $x_v$ if $v\in B_c$ and to zero otherwise. Let $x,y\in L$ be incomparable. If they lie in the fibres of two distinct atoms, then $u=x\wedge y\in P$, $w=x\vee y\in Q$, and $\delta(u)\cup\delta(w)$ is bicolored by Lemma~\ref{lem:HNfacts}(d); so $u\in P^\bullet$ and $w\in Q^\bullet$, the class of $x_xx_y$ in $K[L]$ lies in $\fb$, and $\varphi_c$ maps the relation of $x,y$ into $J_c$, because $x$ or $y$ is not in $F_c$. Otherwise $x$ and $y$ lie in some $B_e$. If $e=c$, the relation is mapped into $I_{B_c}$. If $e\ne c$, one of $x,y$ lies in $F_e$, hence so does one of $x\wedge y,x\vee y$, and both monomials are mapped to zero. Since $\varphi_c$ also maps the generators of $\fb$ into $J_c$, it induces a surjection $\psi_c:K[L]/\fb\to H_c$. The composition $\pi_c\circ\psi_c$ is induced by the map killing the variables of all the fibres, which does not depend on $c$, so we get a homomorphism $\psi:K[L]/\fb\to H_{c_1}\times_C\cdots\times_CH_{c_s}$.
		
		Conversely, the inclusions $B_c\subseteq L$ induce homomorphisms $A_c\to K[L]$ mapping $J_c$ into $\fb$, hence homomorphisms $\iota_c:H_c\to K[L]/\fb$, and $\iota=\iota_c\circ\sigma_c$ does not depend on $c$, being induced by $T_0\to K[L]$. Every element of the fibre product can be written uniquely as $(\sigma_{c_1}(a)+k_1,\dots,\sigma_{c_s}(a)+k_s)$ with $a\in C$ and $k_i\in K_{c_i}/J_0K_{c_i}$, and we send it to $\iota(a)+\sum_i\iota_{c_i}(k_i)$. This map is additive, and it is multiplicative because $\iota_{c_i}(k_i)\iota_{c_j}(k_j')=0$ for $i\ne j$, the products of variables of two distinct fibres being in $\fb$. Its composition with $\psi$ fixes the classes of the variables, so $\psi$ is injective. Finally $\psi$ is surjective: $\psi(\iota(a))=(\sigma_{c_1}(a),\dots,\sigma_{c_s}(a))$, and if $k\in K_{c_i}/J_0K_{c_i}$ is the class of an element of the ideal of $A_{c_i}$ generated by the variables of $F_{c_i}$, then $\psi(\iota_{c_i}(k))$ has $k$ in the $i$-th place and zero elsewhere, since the variables of $F_{c_i}$ vanish in $H_e$ for $e\ne c_i$.
	\end{proof}
	
	\section{Depth by successive colons}\label{sec:depth}
	
	We now prove Theorem A. We start from the toric component of $K[L]$, which will be the last quotient of our filtration, and then we identify, one at a time, the colon ideals of the differences of the variables of the atoms.
	
	\subsection{The toric component}\label{subsec:toric}
	By \cite[Theorem 3.1]{HN}, $G=S/P_L$ is isomorphic to the semigroup ring $K[M]$, where $M$ is the affine semigroup generated by the vectors $(1,v(x))$, $x\in L$, and $v$ is the Jordan--H\"older valuation of $L$; the vector $v(x)$ consists of the level of $x$ and of the indicator vector of $\beta(x)$. For a product $\chi=x_{y_1}\cdots x_{y_N}$ of generators of $G$, we put $N(\chi)=N$, we let $d(\chi)$ be the sum of the levels of the elements $y_i$, and for $e\in X\sqcup Y$ we let $\nu_e(\chi)$ be the number of indices $i$ with $e\in\delta(y_i)$. Since $e\in\delta(y)$ if and only if $e\notin\beta(y)$ for $e\in X$, and if and only if $e\in\beta(y)$ for $e\in Y$, the vector $g=(N,d,\nu)\in\Z\times\Z\times\Z^{X\sqcup Y}$ is obtained from the exponent of $\chi$ in $K[M]$ by an invertible linear change of coordinates. From now on we identify $M$ with its image in these coordinates and write $\chi^g$ for the corresponding monomial of $G$. The generator $x_p$ has coordinates $(1,0,0)$, $x_c$ has coordinates $(1,1,0)$ for $c\in A_\dm$, and the differences of consecutive generators along maximal chains of $P$ and of $Q$ are the vectors $(0,0,\pm\epsilon_e)$, where $\epsilon_e$ is a unit vector; so $\gp(M)=\Z^{2+|X|+|Y|}$.
	
	\begin{proposition}\label{prop:normal}
		Let $L$ be a finite modular lattice with exactly one diamond. Then $S/P_L$ is a normal Cohen--Macaulay domain over every field.
	\end{proposition}
	
	\begin{proof}
		We show that $M$ is normal; then $K[M]$ is a normal domain \cite[Theorem 6.1.4]{BH}, and it is Cohen--Macaulay by Hochster's theorem \cite{Ho}. For a product of generators and $E\in\cE$, let $n_E$ be the number of factors $x$ with $E\in\beta(x)$; so $n_E=N-\nu_E$ if $E\in X$ and $n_E=\nu_E$ if $E\in Y$. Let $g\in\gp(M)$ with $kg\in M$ for some $k\ge1$. If $N=0$, then $kg=0$ and $g=0$. Otherwise, by \cite[Lemma 7.4(a)]{HN}, $kg$ is the degree of a multichain $y_1\le\cdots\le y_{kN}$ of $L$. For each $E\in\cE$, the indices $i$ with $E\in\beta(y_i)$ form a final segment of length $kn_E$; hence $\beta$ is constant on each block $\{(j-1)k+1,\dots,jk\}$, $1\le j\le N$, and we call $b_j$ its value on the $j$-th block. Let $l_j$ and $h_j$ be the levels of the first and the last element of the $j$-th block. By \cite[Lemma 4.4(c)]{HN}, $\beta^{-1}(b_j)$ is an interval whose levels are consecutive integers, so every integer between $l_j$ and $h_j$ is the level of an element with $\beta$-value $b_j$. The average level in the $j$-th block lies between $l_j$ and $h_j$, and these averages add up to $d$; so $\sum_jl_j\le d\le\sum_jh_j$, and we can choose integers $s_j\in[l_j,h_j]$ with $\sum_js_j=d$. If $x_j$ has level $s_j$ and $\beta(x_j)=b_j$, then $x_1\cdots x_N$ has degree $g$, so $g\in M$.
	\end{proof}
	
	All the atoms of the diamond have level one and $\beta$-value $X$, so their variables have the same image in $G$. The next lemma shows that, when every atom is complemented in its fibre, these identifications are all that is needed to pass from $K[L]$ to $G$.
	
	\begin{lemma}\label{lem:atom-differences}
		Let $c_1,\dots,c_s$ be the atoms of the diamond, and put $\ell_i=x_{c_i}-x_{c_s}$ for $1\le i<s$. If every atom of the diamond is complemented in its fibre, then $P_L=I_L+(\ell_1,\dots,\ell_{s-1})$.
	\end{lemma}
	
	\begin{proof}
		By \cite[Theorem 3.1]{HN}, $P_L$ is the kernel of the map $S\to K[M]$ which sends $x_y$ to the monomial with exponent $(1,v(y))$. All the atoms have the same level and the same $\beta$-value, so $\ell_i\in P_L$, and $I_L\subseteq P_L$. Put $J=I_L+(\ell_1,\dots,\ell_{s-1})$. Since the monomials of $K[M]$ are linearly independent, it suffices to show that two monomials of $S$ with the same image in $K[M]$ are congruent modulo $J$. Let $g=(N,d,\nu)$ be their common degree; we may assume $N\ge1$.
		
		By \cite[Lemma 7.4(a)]{HN}, every monomial of degree $g$ is congruent modulo $I_L$ to a product $x_{y_1}\cdots x_{y_N}$ with $y_1\le\cdots\le y_N$. The $\beta$-values of the elements $y_i$ are determined by $g$, since a label which occurs in $n$ of them occurs in the last $n$. If $k$ of the elements $y_i$ lie in $Q$, then $N-d+k$ of them lie in $P$, and the remaining $d-2k$ lie in a single fibre $F_c$, between those of $P$ and those of $Q$. Let $k^*$ be the largest value of $k$ for the multichains of degree $g$. We show that every such multichain is congruent modulo $J$ to one with $k^*$ elements in $Q$, and that any two multichains of degree $g$ with $k^*$ elements in $Q$ are congruent modulo $J$.
		
		Let $y_1\le\cdots\le y_N$ have $k<k^*$ elements in $Q$, and let $i=N-d+k+1$ and $j=N-k$ be the positions of the first and of the last element in $F_c$; since $d\ge2k^*\ge2k+2$, we have $i<j$. In a multichain of degree $g$ with $k^*$ elements in $Q$, the $i$-th element lies in $P$ and the $j$-th one in $Q$; so $\beta(y_i)=X\setminus A$ and $\beta(y_j)=X\cup B$, where $A$ is a filter of $X$ contained in $R_c$ and $B$ is an order ideal of $Y$ contained in $V_c$, since $y_i,y_j\in F_c$. In other words, $y_i=\langle c,A\rangle$ and $y_j=\langle c,B\rangle$. By Lemma~\ref{lem:HNfacts}(a) the element $v=\langle c,A\cup B\rangle$ exists, and the injectivity of $(\rho,\beta)$ gives $c\wedge v=y_i$ and $c\vee v=y_j$; so $x_{y_i}x_{y_j}=x_cx_v$ in $K[L]$, also when $c$ and $v$ are comparable. Modulo $J$ we may replace $x_c$ by $x_e$ for an atom $e\ne c$. The elements $e$ and $v$ are incomparable, with $e\wedge v=\langle p,A\rangle$ and $e\vee v=\langle q,B\rangle$, so $x_ex_v=x_{\langle p,A\rangle}x_{\langle q,B\rangle}$ in $K[L]$. Replacing $y_i$ and $y_j$ by $\langle p,A\rangle$ and $\langle q,B\rangle$ does not change the $\beta$-values, and the $\rho$-values remain weakly increasing; since $(\rho,\beta)$ is a lattice embedding, we obtain a multichain with $k+1$ elements in $Q$. Repeating this step we reach $k^*$.
		
		Finally, let two multichains of degree $g$ have $k^*$ elements in $Q$. By the injectivity of $(\rho,\beta)$ they coincide in $P$ and in $Q$, and also in the middle if they use the same fibre. If they use the fibres of two distinct atoms $c$ and $c'$, the defects of their middle elements lie in $(R_c\cup V_c)\cap(R_{c'}\cup V_{c'})=\emptyset$, so these elements are $c$ and $c'$, and the two monomials are congruent modulo $J$.
	\end{proof}
	
	\subsection{Colon ideals and the proof of Theorem A}\label{subsec:colons}
	The computation of the colon ideals requires uncolored labels on both sides of the diamond, which we obtain from Lemma~\ref{lem:bounds}. Let $\widetilde L$ be as in that lemma. The new elements $0'$ and $1'$ have the uncolored defects $\{e_0\}$ and $\{e_1\}$, and the defects of the old elements do not change, so the sets $P^\bullet$ and $Q^\bullet$ of $\widetilde L$ are those of $L$. Hence the rings $K[\widetilde L]$, $A_c$, $T_0$, $H_c$ and $C$ of $\widetilde L$ are obtained from those of $L$ by adjoining the two variables $x_{0'}$ and $x_{1'}$. The same holds for the toric component, since in a monomial of degree $N$ the exponents of $x_{0'}$ and $x_{1'}$ are determined by the number of factors whose $\beta$-value contains $e_0$ and $e_1$, respectively. All the maps and colon ideals below are compatible with this extension, so the statements for $L$ follow from those for $\widetilde L$ by setting the two new variables equal to zero, which lowers depths and dimensions by two.
	
	We first show that the rings $H_c$ and $C$ of Section~\ref{sec:sequence} are Cohen--Macaulay, by writing their defining ideals as intersections of face ideals of Hibi rings.
	
	\begin{proposition}\label{prop:branch-depth}
		Suppose that $U_-$ and $U_+$ are nonempty, that $H_-\subseteq\max X$ and that $H_+\subseteq\min Y$. Then, for every $c\in A_\dm$, the ring $H_c$ is Cohen--Macaulay of dimension $r$ and $x_c$ is a nonzerodivisor on $H_c$. Moreover, $C$ is Cohen--Macaulay of dimension $r-1$.
	\end{proposition}
	
\begin{figure}[htbp]
		\centering
		\begin{tikzpicture}[x=0.73cm,y=0.64cm]
			\begin{scope}
				\foreach \n/\l/\x/\y/\p in {s/s_2/-.6/0/below,u/s_1/1.1/1/right,m/\mu/0/2/right,j/j/-.65/3/above,t/t_3/.7/3/above} \node[dot,label={[lab]\p:$\l$}] (\n) at (\x,\y) {};
				\node[sq,label={[lab]left:$\bar h$}] (hl) at (-.6,1) {};
				\foreach \s/\t in {s/hl,hl/m,u/m,m/j,m/t} \draw (\s)--(\t);
				\node[lab] at (0,-1.05) {$Z_{h\lambda}$};
			\end{scope}
			\begin{scope}[xshift=4.05cm]
				\foreach \n/\l/\x/\y/\p in {h/h/-1.1/0/below,s/s_2/.05/0/below,l/\lambda/-.55/1/left,u/s_1/1.05/1/right,t/t_3/.5/3/above} \node[dot,label={[lab]\p:$\l$}] (b\n) at (\x,\y) {};
				\node[sq,label={[lab]left:$\bar j$}] (bm) at (0,2) {};
				\foreach \s/\t in {h/l,s/l,l/m,u/m,m/t} \draw (b\s)--(b\t);
				\node[lab] at (0,-1.05) {$Z_{\mu j}$};
			\end{scope}
			\begin{scope}[xshift=8.1cm]
				\foreach \n/\l/\x/\y/\p in {s/s_2/-.6/0/below,u/s_1/1.1/1/right,t/t_3/.5/3/above} \node[dot,label={[lab]\p:$\l$}] (c\n) at (\x,\y) {};
				\node[sq,label={[lab]left:$\bar h$}] (chl) at (-.6,1) {};
				\node[sq,label={[lab]left:$\bar j$}] (cm) at (0,2) {};
				\foreach \s/\t in {s/hl,hl/m,u/m,m/t} \draw (c\s)--(c\t);
				\node[lab] at (0,-1.05) {$Z_{h\lambda}\cap Z_{\mu j}$};
			\end{scope}
		\end{tikzpicture}
		\caption{The contractions of $\Pi_{c_1}$ along $h\lessdot\lambda$, along $\mu\lessdot j$, and along both.}\label{fig:contractions}
	\end{figure}
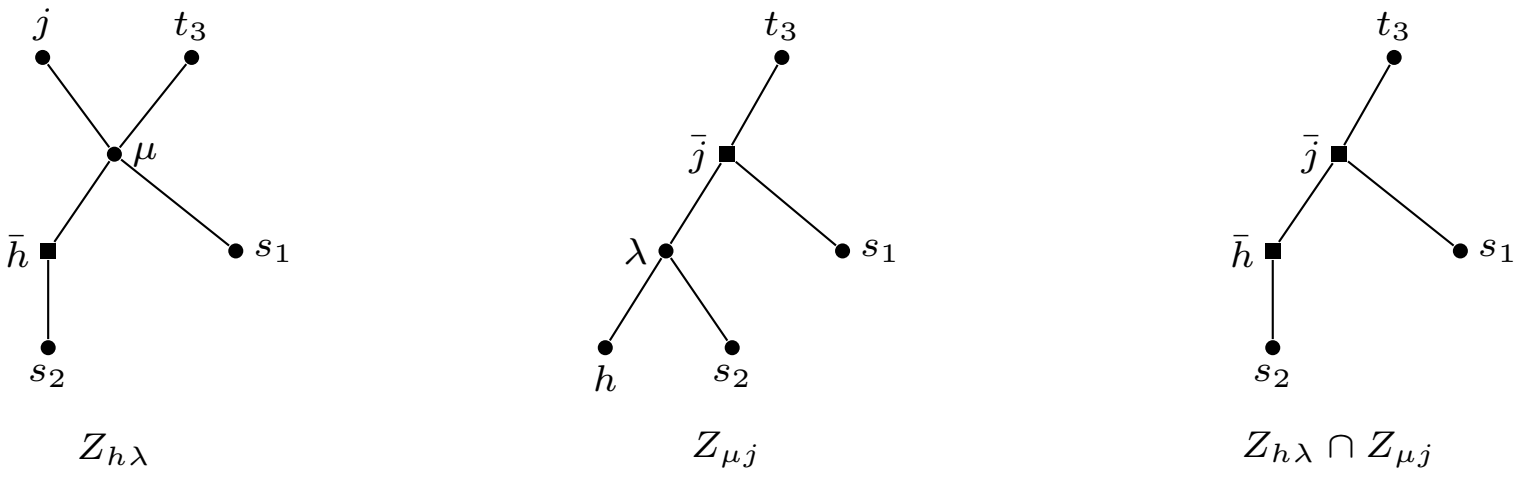

	\begin{proof}
		We identify $B_c$ with $\cJ(\Pi_c)$ through $\gamma_c$ (Lemma~\ref{lem:Bc}). Since $\gamma_c(P)$ consists of all the order ideals of $X$, the order of $\Pi_c$ induces on $X$ its original order. Hence $h\lessdot\lambda$ in $\Pi_c$ for every $h\in H_-$: the elements below $\lambda$ are those of $X\setminus R_c$, and $h$ is maximal in $X$. Dually, $\mu\lessdot j$ for every $j\in H_+$. Similarly, $T_0$ is the Hibi ring of $\cJ(\Pi_0)$, where $\Pi_0$ is the ordinal sum of $X$, a one-element poset $\{\theta\}$ and $Y$: the order ideals of $\Pi_0$ not containing $\theta$ correspond to the elements of $P$, and those containing $\theta$ to the elements of $Q$. In $\Pi_0$ we have $h\lessdot\theta$ for $h\in H_-$ and $\theta\lessdot j$ for $j\in H_+$.
		
		Let $A=K[\cJ(\Pi)]$ be one of the rings $A_c$ and $T_0$, let $J$ be the corresponding ideal $J_c$ or $J_0$, and let $\mathcal I$ be the set of the covers $h\lessdot\lambda$ and $\mu\lessdot j$ (respectively, $h\lessdot\theta$ and $\theta\lessdot j$) just described, with $h\in H_-$ and $j\in H_+$. For a monomial of $A$ and $e\in\Pi$, let $z_e$ be the exponent of $s_e$ in the identification of Section~\ref{subsec:lattices}, that is, the number of factors whose order ideal contains $e$. For a cover $\alpha=(e,f)\in\mathcal I$, the number $z_e-z_f$ is nonnegative and additive, so the monomials with $z_e>z_f$ span an ideal $\mathfrak p_\alpha$ of $A$, and $A/\mathfrak p_\alpha$ has a $K$-basis formed by the monomials with $z_e=z_f$. If $\alpha=(h,\lambda)$, then $z_h-z_\lambda$ is the number of factors in $P$ whose $\beta$-value contains $h$, since the elements of $F_c\cup Q$ contain both $h$ and $\lambda$; the same holds for $(h,\theta)$. If $\alpha=(\mu,j)$ or $\alpha=(\theta,j)$, then $z_e-z_f$ is the number of factors in $Q$ whose $\beta$-value does not contain $j$, since $j$ is uncolored and only occurs in $\beta$-values of elements of $Q$.
		
		We claim that $J=\bigcap_{\alpha\in\mathcal I}\mathfrak p_\alpha$. Every generator $x_ux_w$ of $J$ lies in each $\mathfrak p_\alpha$, since $H_-\subseteq\beta(u)$ and $H_+\cap\beta(w)=\emptyset$. Conversely, write a monomial of the intersection as a standard monomial $x_{y_1}\cdots x_{y_N}$ with $y_1\le\cdots\le y_N$. Since $H_-$ and $H_+$ are nonempty, it has factors in $P$ and in $Q$; the largest factor $u$ in $P$ contains every $h\in H_-$, and the smallest factor $w$ in $Q$ contains no $j\in H_+$. So $u\in P^\bullet$, $w\in Q^\bullet$, and $x_ux_w$ divides the monomial.
		
		For $T\subseteq\mathcal I$ we put $\mathfrak p_T=\sum_{\alpha\in T}\mathfrak p_\alpha$, with $\mathfrak p_\emptyset=0$, and we let $\Pi/T$ be the poset obtained from $\Pi$ by contracting the covers in $T$; see Figure~\ref{fig:contractions}. It has $|\Pi|-|T|$ elements. Indeed, in $\Pi_c$ the covers in $T$ identify $\lambda$ with some elements of $H_-$ and $\mu$ with some elements of $H_+$. Each of these two blocks is convex, since its elements other than $\lambda$, respectively $\mu$, are pairwise incomparable and covered by $\lambda$, respectively cover $\mu$; and every element of the first block is smaller than every element of the second one, since $\lambda<\mu$. So the contraction creates no cycle. In $\Pi_0$ there is a single block, formed by $\theta$ and some elements of $H_-$ and $H_+$, which is convex because $H_-\subseteq\max X$, $H_+\subseteq\min Y$ and $X<\theta<Y$ in $\Pi_0$. In both cases the covers in $T$ form a tree on each block, so the contraction removes exactly $|T|$ elements.
		
		An order ideal of $\Pi$ satisfies $z_e=z_f$ for all $(e,f)\in T$ if and only if it is the inverse image of an order ideal of $\Pi/T$. A monomial of $A$ does not lie in $\mathfrak p_T$ if and only if it satisfies these equalities, and since the differences $z_e-z_f$ are nonnegative on each factor, this happens if and only if every factor of its standard form satisfies them. Hence $A/\mathfrak p_T$ is isomorphic to the Hibi ring of $\cJ(\Pi/T)$, which is a Cohen--Macaulay domain of dimension $\dim A-|T|$ (Section~\ref{subsec:lattices}).
		
		Now let $T,V\subseteq\mathcal I$ be disjoint, with $V\ne\emptyset$, and put $E(T,V)=A/\bigcap_{\alpha\in V}\mathfrak p_{T\cup\{\alpha\}}$. We show by induction on $|V|$ that $E(T,V)$ is Cohen--Macaulay of dimension $\dim A-|T|-1$. If $|V|=1$, this has just been proved. Otherwise we choose $\alpha\in V$, put $V'=V\setminus\{\alpha\}$, and consider the exact sequence
		\[
		0\longrightarrow E(T,V)\longrightarrow E(T,V')\oplus A/\mathfrak p_{T\cup\{\alpha\}}\longrightarrow E(T\cup\{\alpha\},V')\longrightarrow0,
		\]
		in which the first map is diagonal and the second one is the difference of the two residues. Its last term is $E(T\cup\{\alpha\},V')$ because all the ideals involved are spanned by monomials, so that the sum of $\mathfrak p_{T\cup\{\alpha\}}$ and of the intersection defining $E(T,V')$ is the intersection of the sums. By induction, the middle term has depth $\dim A-|T|-1$ and the last one has depth $\dim A-|T|-2$, so $\depth E(T,V)\ge\dim A-|T|-1$ by (D3); and $\dim E(T,V)=\dim A-|T|-1$, since its minimal primes are among those of the rings $A/\mathfrak p_{T\cup\{\alpha\}}$, $\alpha\in V$. For $T=\emptyset$ and $V=\mathcal I$ we have $E(\emptyset,\mathcal I)=A/J$, and we obtain the assertions on $H_c$ and $C$, since $\dim A_c=r+1$ and $\dim T_0=r$.
		
		Finally, $\gamma_c(c)=X\cup\{\lambda\}$ satisfies all the equalities $z_e=z_f$ with $(e,f)\in\mathcal I$, so $x_c$ is nonzero in each of the domains $A_c/\mathfrak p_\alpha$, $\alpha\in\mathcal I$. As $H_c$ embeds into their product, $x_c$ is a nonzerodivisor on $H_c$.
	\end{proof}
	
	We can now identify the colon ideals of Section~\ref{sec:outline}, with $c_1,\dots,c_s$, $\ell_i$ and $I^{(i)}$ as defined there. The first step differs from the following ones, because all the forms $\ell_i$ involve the variable $x_{c_s}$.
	
	\begin{theorem}\label{thm:successive-colons}
		Suppose that every atom of the diamond is complemented in its fibre, that every $D\in\cD(L)$ is disjoint from $P^\bullet$ or from $Q^\bullet$, and that the hypotheses of Proposition~\ref{prop:branch-depth} hold. Then there are isomorphisms of graded $S$-algebras
		\begin{align*}
			S/(I^{(0)}:\ell_1)&\cong H_{c_1}\times_C H_{c_s},\\
			S/(I^{(i-1)}:\ell_i)&\cong H_{c_i} &&(2\le i<s),\\
			S/I^{(s-1)}&\cong G,
		\end{align*}
		and $S/I^{(i)}$ is Cohen--Macaulay of dimension $r$ for $0\le i<s$.
	\end{theorem}
	
	\begin{proof}
		Put $H_i=H_{c_i}$ and $F=H_1\times_C\cdots\times_CH_s$. Since $x_a\in P_D$ for $a\notin D$, the hypothesis on $\cD(L)$ gives $x_ux_w\in P_D$ for all $u\in P^\bullet$, $w\in Q^\bullet$ and $D\in\cD(L)$, and Proposition~\ref{prop:sequence} applies: the map $K[L]\to F$ is surjective with kernel $\fb$, and the projection $K[L]\to G$ is injective on $\fb$. So an element of $K[L]$ is zero if and only if its images in $G$ and in $F$ are zero. For $f\in K[L]$ we denote by $f_i$ its component in $H_i$.
		
		The form $\ell_i$ vanishes in $G$, and its components in $F$ are $x_{c_i}$ in position $i$, $-x_{c_s}$ in position $s$ and zero elsewhere. Since $x_{c_i}$ and $x_{c_s}$ are nonzerodivisors on $H_i$ and on $H_s$ by Proposition~\ref{prop:branch-depth}, we have $f\ell_1=0$ in $K[L]$ if and only if $f_1=0$ and $f_s=0$. Moreover, the map $K[L]\to H_1\times_CH_s$ is surjective, since a pair with common residue $a\in C$ can be completed to an element of $F$ by the elements $\sigma_{c_i}(a)$. So $I_L:\ell_1$ is the kernel of the surjection $S\to H_1\times_CH_s$.
		
		Let $2\le i<s$. The forms $\ell_1,\dots,\ell_{i-1}$ have zero component in $H_i$; so, if $f\ell_i\in(\ell_1,\dots,\ell_{i-1})K[L]$, then $f_ix_{c_i}=0$, and $f_i=0$. Conversely, suppose that $f_i=0$. Then the common residue of the components of $f$ in $C$ is zero, so the tuple with $f_s$ in position $s$ and zero elsewhere lies in $F$, and it is the image of some $g\in K[L]$. The elements $f\ell_i$ and $g\ell_1$ have the same image in $F$, namely $-f_sx_{c_s}$ in position $s$ and zero elsewhere, and both vanish in $G$; hence $f\ell_i=g\ell_1$. So $I^{(i-1)}:\ell_i$ is the kernel of the surjection $S\to H_i$. Finally $S/I^{(s-1)}\cong G$ by Lemma~\ref{lem:atom-differences}.
		
		We now compute the depths. The fibre product $H_1\times_CH_s$ is the kernel of the surjection
		\[
		H_1\oplus H_s\longrightarrow C,\qquad(h_1,h_s)\longmapsto\pi_{c_1}(h_1)-\pi_{c_s}(h_s),
		\]
		so its depth is at least $r$ by Proposition~\ref{prop:branch-depth} and (D3), and its dimension is $r$, since it is contained in $H_1\oplus H_s$ and maps onto $H_1$. The rings $H_i$, $2\le i<s$, have depth $r$ by Proposition~\ref{prop:branch-depth}, and $G$ has depth $r$ by Proposition~\ref{prop:normal}. Since the kernel of the multiplication by $\ell_i$ on $S/I^{(i-1)}$ is $(I^{(i-1)}:\ell_i)/I^{(i-1)}$, the sequences \eqref{eq:colon-sequence} are exact. Starting from $S/I^{(s-1)}\cong G$, descending induction on $i$ and (D3) show that $\depth S/I^{(i)}\ge r$ for every $i$. Since $S/I^{(i)}$ is a quotient of $K[L]$ and maps onto $G$, and both rings have dimension $r$ (Theorem~\ref{thm:HNA}), its dimension is $r$.
	\end{proof}
	
	\begin{proof}[Proof of Theorem A]
		A Cohen--Macaulay quotient of a polynomial ring is unmixed \cite[Theorem 2.1.2]{BH}, so (a) implies (b), and (b) and (c) are equivalent by Theorem~\ref{thm:HNBC}(b). Suppose that (c) holds. By Lemma~\ref{lem:bounds} and the remarks at the beginning of this subsection, we may assume that $U_-$ and $U_+$ are nonempty. By Theorem~\ref{thm:HNBC}, every atom of the diamond is complemented in its fibre; by Lemma~\ref{lem:faces}(a), every $D\in\cD(L)$ is disjoint from $P^\bullet$ or from $Q^\bullet$; and by Lemma~\ref{lem:faces}(c), $H_-\subseteq\max X$ and $H_+\subseteq\min Y$. So Theorem~\ref{thm:successive-colons} applies, and $K[L]=S/I^{(0)}$ is Cohen--Macaulay.
	\end{proof}
	
	For the lattice of Example~\ref{ex:running}, Example~\ref{ex:posets} and Lemma~\ref{lem:noN} show that $I_L$ has seven minimal primes, all of height $18-7=11$. So $K[L]$ is Cohen--Macaulay by Theorem A, although no atom of the diamond is alone in its fibre.
	
	The assumption that $L$ has only one diamond cannot be dropped in Theorem A.
	
	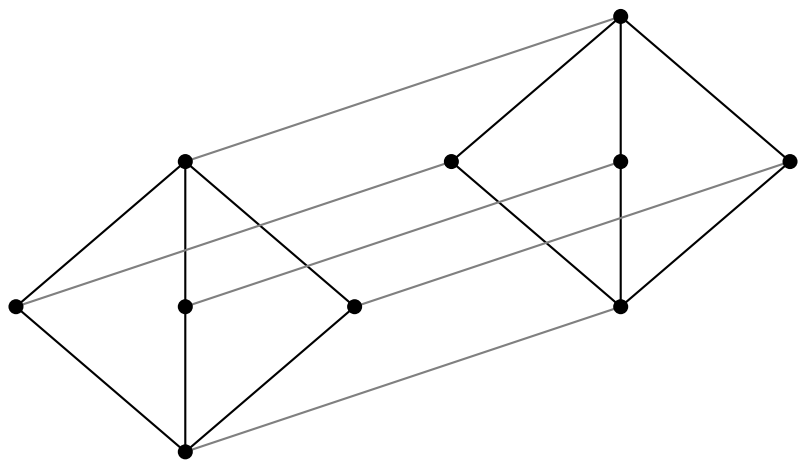
\begin{figure}[htbp]
		\centering
		\begin{tikzpicture}[x=0.8cm,y=0.8cm]
			\foreach \n/\x/\y in {0/0/0,a/-1.4/1.2,b/0/1.2,c/1.4/1.2,1/0/2.4} {\coordinate (\n0) at (\x,\y); \coordinate (\n1) at (\x+3.6,\y+1.2);}
			\foreach \u/\v in {0/a,0/b,0/c,a/1,b/1,c/1} {\draw (\u0)--(\v0); \draw (\u1)--(\v1);}
			\foreach \n in {0,a,b,c,1} {\draw[gray] (\n0)--(\n1); \node[dot] at (\n0) {}; \node[dot] at (\n1) {};}
		\end{tikzpicture}
		\caption{The lattice $M_3\times C_2$ of Remark~\ref{rem:two-diamonds}.}\label{fig:two-diamonds}
	\end{figure}
	
	\begin{remark}\label{rem:two-diamonds}
		Let $L=M_3\times C_2$ be the product of the diamond with three atoms and of a chain with two elements; see Figure~\ref{fig:two-diamonds}. It is a modular lattice with ten elements and rank three, and its only diamonds are the two copies of $M_3$. A computation with Macaulay2 \cite{M2}, over $\mathbb Q$ and over $\Z/2\Z$, shows that $I_L$ is radical and unmixed, with seven minimal primes, all of height $7$, while $\dim K[L]=3$ and $\depth K[L]=2$. That $K[L]$ is not Cohen--Macaulay can also be seen from its $h$-polynomial $1+7t+9t^2+t^3-2t^4$, which has a negative coefficient \cite[Corollary 4.1.10]{BH}.
	\end{remark}
	
	When an atom of the diamond is alone in its fibre, condition (c) of Theorem A only has to be checked at that atom.
	
	\begin{theorem}\label{thm:singleton}
		Let $L$ be a finite modular lattice with exactly one diamond, and suppose that $F_z=\{z\}$ for some atom $z$ of the diamond. Then $K[L]$ is Cohen--Macaulay if and only if $\rk D=r-1$ for every $D\in\cD(L)$ containing $z$.
	\end{theorem}
	
	\begin{proof}
		The condition is necessary by Theorem A. Suppose that it holds. By Lemma~\ref{lem:bounds} we may assume that $U_-$ and $U_+$ are nonempty. If an atom $c\ne z$ were not complemented in its fibre, Lemma~\ref{lem:HNfacts}(b) would give a member of $\cD(L)$ through $z$ of rank at most $r-2$; and $z$ is complemented in its fibre, which is $\{z\}$. By Lemma~\ref{lem:faces}(c), applied to $z$, we have $H_-\subseteq\max X$ and $H_+\subseteq\min Y$.
		
		Let $u\in P^\bullet$ and $w\in Q^\bullet$, so that all the labels of $\delta(u)\cup\delta(w)$ have a color. If at least three colors occurred in $\delta(u)\cup\delta(w)$, then Lemma~\ref{lem:HNfacts}(e), applied to $z$ with $X'=\delta(u)$ and $Y'=\delta(w)$, would give a closed distributive set containing $u$, $z$ and $w$, and a member of $\cD(L)$ containing it would meet both $P^\bullet$ and $Q^\bullet$, against Lemma~\ref{lem:faces}(a). So $\delta(u)\cup\delta(w)$ is bicolored, and by Lemma~\ref{lem:HNfacts}(d), $u$ and $w$ are the meet and the join of two incomparable elements in the fibres of two distinct atoms. A member $D$ of $\cD(L)$ containing $u$ and $w$ would contain these two elements, since it is closed, against Lemma~\ref{lem:Bc}(a). Hence no member of $\cD(L)$ meets both $P^\bullet$ and $Q^\bullet$, and $K[L]$ is Cohen--Macaulay by Theorem~\ref{thm:successive-colons}.
	\end{proof}
	
	\subsection{Hilbert series}\label{sec:hilb}
	The exact sequences \eqref{eq:colon-sequence} also give the Hilbert series of $K[L]$. For a graded module $M$ we write $\operatorname{Hilb}_M(t)=\sum_{N\ge0}(\dim_KM_N)t^N$. The Hilbert series of the toric component can be computed by counting multichains of $\Delta$, as follows.
	
	\begin{proposition}\label{prop:series}
		Suppose that $\rk D=r-1$ for every $D\in\cD(L)$. Then
		\begin{equation}\label{eq:hilbert-filtration}
			\operatorname{Hilb}_{K[L]}(t)=\operatorname{Hilb}_G(t)+t\Bigl(\sum_{c\in A_\dm}\operatorname{Hilb}_{H_c}(t)-\operatorname{Hilb}_C(t)\Bigr).
		\end{equation}
		Moreover, for every finite modular lattice $L$ with exactly one diamond, let $\omega(b)$ be the difference between the largest and the smallest level of an element $x\in L$ with $\beta(x)=b$, for $b\in\Delta$. Then, for every $N\ge0$,
		\begin{equation}\label{eq:toric-hilbert-function}
			\dim_KG_N=\sum_{b_1\subseteq\cdots\subseteq b_N\ \text{in}\ \Delta}\Bigl(1+\sum_{j=1}^N\omega(b_j)\Bigr).
		\end{equation}
	\end{proposition}
	
	\begin{proof}
		As in the proof of Theorem A, the hypotheses of Theorem~\ref{thm:successive-colons} hold, possibly after adding two polynomial variables, which multiplies all the Hilbert series by $(1-t)^{-2}$. The exact sequences \eqref{eq:colon-sequence} give $\operatorname{Hilb}_{S/I^{(i-1)}}=t\operatorname{Hilb}_{S/(I^{(i-1)}:\ell_i)}+\operatorname{Hilb}_{S/I^{(i)}}$ for $1\le i<s$, and adding them we obtain \eqref{eq:hilbert-filtration}, since $\operatorname{Hilb}_{H_{c_1}\times_CH_{c_s}}=\operatorname{Hilb}_{H_{c_1}}+\operatorname{Hilb}_{H_{c_s}}-\operatorname{Hilb}_C$ by the exact sequence in the proof of Theorem~\ref{thm:successive-colons}.
		
		The monomials of $G$ of degree $N$ correspond to the vectors $(N,d,\nu)$ of $M$. By \cite[Lemma 7.4(a)]{HN} every such vector is the degree of a multichain $y_1\le\cdots\le y_N$ of $L$, and the $\beta$-values $b_1\subseteq\cdots\subseteq b_N$ of the elements $y_i$ are determined by the label counts, since the positions of the elements whose $\beta$-value contains a given label form a final segment. Conversely, given $b_1\subseteq\cdots\subseteq b_N$ in $\Delta$, we may choose any element of $\beta^{-1}(b_j)$ at the $j$-th position, and by \cite[Lemma 4.4(c)]{HN} the levels of these elements form an interval of integers of length $\omega(b_j)$. So the total level takes exactly $1+\sum_j\omega(b_j)$ values, and each of them gives one monomial of $G$ of degree $N$.
	\end{proof}
	
	Both formulas can be evaluated on finite posets. By inclusion--exclusion on the monomial bases, the proof of Proposition~\ref{prop:branch-depth} gives $\operatorname{Hilb}_{A/J}(t)=\sum_{\emptyset\ne T\subseteq\mathcal I}(-1)^{|T|+1}\operatorname{Hilb}_{K[\cJ(\Pi/T)]}(t)$ for $A/J=H_c$ or $C$, possibly after adding the bounds of Lemma~\ref{lem:bounds}. For the toric component, grouping the multichains in \eqref{eq:toric-hilbert-function} according to the chain $E$ of their distinct elements, possibly empty, we get
	\[
	\operatorname{Hilb}_G(t)=\sum_E\Bigl(\frac{t}{1-t}\Bigr)^{|E|}\Bigl(1+\frac{\sum_{b\in E}\omega(b)}{1-t}\Bigr),
	\]
	since each positive multiplicity contributes a factor $t/(1-t)$, which becomes $t/(1-t)^2$ when it is weighted by its value.
	
	\begin{example}\label{ex:hilbert-outline}
		Let $L$ be the lattice of Example~\ref{ex:outline}, and write $\operatorname{Hilb}_R(t)=h_R(t)/(1-t)^{\dim R}$. The quotients of $K[B_g]$ by $(d,e)$, by $(i)$ and by $(d,e,i)$ are the Hibi rings of the sublattices $\{o,a,b,c,g,i\}$, $P\cup\{g\}$ and $\{o,a,b,c,g\}$, whose $h$-polynomials are $1+t$, $1+2t$ and $1+t$, respectively; so the exact sequence of Example~\ref{ex:outline} gives $h_{H_g}=h_{H_z}=1+3t+t^2$. In the same way one finds $h_{H_h}=1+4t+2t^2$ and $h_C=1+3t+t^2$. The function $\omega$ takes the value $2$ at $X=\beta(e)$ and the value $1$ at $\beta(d)=\beta(f)$, and it vanishes elsewhere; so \eqref{eq:toric-hilbert-function} gives $h_G=1+4t+2t^2$. Hence \eqref{eq:hilbert-filtration} gives
		\[
		h_{K[L]}=h_G+t\bigl(h_{H_g}+h_{H_h}+h_{H_z}-(1-t)h_C\bigr)=1+6t+10t^2+6t^3+t^4.
		\]
	\end{example}
	
	\subsection{Singleton fibres}\label{subsec:singleton-fibres}
	In this subsection we prove Theorem B. When every atom of the diamond is alone in its fibre, every element of $L$ outside the diamond lies in $P$ or in $Q$, and $K[L]$ can be described directly; no rank condition is needed. The next proposition contains Theorem B, since $P\cong\cJ(X)$ and $Q\cong\cJ(Y)$.
	
	\begin{proposition}\label{prop:singleton-fibres}
		Suppose that $F_c=\{c\}$ for every atom $c$ of the diamond. Then $K[L]$ is Cohen--Macaulay, and
		\[
		\operatorname{Hilb}_{K[L]}(t)=(1+st+st^2+t^3)\operatorname{Hilb}_{K[P]}(t)\operatorname{Hilb}_{K[Q]}(t).
		\]
		Moreover, $K[L]$ is Gorenstein if and only if the posets $X$ and $Y$ are pure, where the empty poset is pure. If $s=3$, then $K[L]$ is the quotient of $T_0[x_{c_1},x_{c_2},x_{c_3}]$ by a regular sequence of three quadrics.
	\end{proposition}
	
	\begin{proof}
		We first study the ring $E=K[y_1,\dots,y_s]/(y_iy_j-y_1y_2:1\le i<j\le s)$, and we put $v=y_1y_2$. If $i\ne j$ and $k\notin\{i,j\}$, then $vy_i=y_jy_ky_i=y_iy_ky_j=vy_j$; so, for $N\ge2$, the component $E_N$ is spanned by the $s$ powers $y_i^N$ and by $vy_1^{N-2}$. To see that these elements are linearly independent, let $e_1,\dots,e_{s+1}$ be the standard basis of $K^{s+1}$, and consider the homomorphism $E\to K[t]^{s+1}$ which sends $y_i$ to $(e_i+e_{s+1})t$; it is well defined, since $y_iy_j$ and $y_1y_2$ are both mapped to $e_{s+1}t^2$ for $i\ne j$. The images of $y_i^N$ and of $vy_1^{N-2}$ are $(e_i+e_{s+1})t^N$ and $e_{s+1}t^N$, which are linearly independent, and in degrees $0$ and $1$ the images of $1$ and of $y_1,\dots,y_s$ are linearly independent as well. So this homomorphism is injective, and we identify $E$ with its image. Put $V=K^{s+1}$ and $\mathbf1=(1,\dots,1)$, and let $U$ be the kernel of the linear form $\epsilon(v_1,\dots,v_{s+1})=v_{s+1}-\sum_{i=1}^sv_i$. Then $E_0=K\mathbf1$, $E_1=Ut$ and $E_N=Vt^N$ for $N\ge2$, so that $\operatorname{Hilb}_E(t)=(1+(s-1)t+t^2)/(1-t)$.
		
		Let $w\in E_2$ be the element with image $\mathbf1t^2$. Multiplication by $w$ is injective, and the components of $E/wE$ are $K$, $U$, $V/K\mathbf1$ and $V/U$ in degrees $0,1,2,3$, and zero in higher degrees; so $w$ is a parameter of the one-dimensional ring $E$, and $E$ is Cohen--Macaulay. The componentwise product induces a pairing $U\times V/K\mathbf1\to V/U\cong K$, which is perfect, since the bilinear form $(u,v)\mapsto\epsilon(uv)$ on $V$ is nondegenerate and the orthogonal complement of $U$ is $K\mathbf1$. Hence the socle of $E/wE$ has no nonzero elements of degree one or two, and it is the one-dimensional component of degree three. By \cite[Lemma 1.2.19 and Theorem 3.2.10]{BH}, $E$ is Gorenstein.
		
		Since every fibre is a singleton, every pair of incomparable elements of $L$ lies in $P$, in $Q$ or in $[p,q]$, and therefore $K[L]=(T_0\otimes_KE)/(x_px_q-v)$, where $y_i$ is mapped to $x_{c_i}$. Tensoring the embedding of $E$ with $T_0$, we get an embedding of $T_0\otimes_KE$ into $T_0[t]^{s+1}$, which maps $x_px_q-v$ to the vector with entries $x_px_q$ in the first $s$ positions and $x_px_q-t^2$ in the last one. All these entries are nonzero elements of the domain $T_0[t]$, so $x_px_q-v$ is a nonzerodivisor on $T_0\otimes_KE$, and the exact sequence
		\[
		0\longrightarrow(T_0\otimes_KE)(-2)\xrightarrow{\ x_px_q-v\ }T_0\otimes_KE\longrightarrow K[L]\longrightarrow0
		\]
		gives $\operatorname{Hilb}_{K[L]}=(1-t^2)\operatorname{Hilb}_{T_0}\operatorname{Hilb}_E$, which is the stated formula, since $\operatorname{Hilb}_{T_0}=\operatorname{Hilb}_{K[P]}\operatorname{Hilb}_{K[Q]}$.
		
		By (D4), $T_0\otimes_KE$ is Cohen--Macaulay, and its type is the product of the types of $K[P]$, $K[Q]$ and $E$. Passing to the quotient by the homogeneous nonzerodivisor $x_px_q-v$ preserves the Cohen--Macaulay property and the type \cite[Theorem 2.1.2 and Lemma 1.2.19]{BH}. So $K[L]$ is Cohen--Macaulay, and, since $E$ is Gorenstein, its type is the product of the types of $K[P]\cong K[\cJ(X)]$ and $K[Q]\cong K[\cJ(Y)]$. A Cohen--Macaulay ring is Gorenstein if and only if its type is one \cite[Theorem 3.2.10]{BH}, and by Hibi's criterion \cite[p.~105, Corollary (d)]{H} the ring $K[\cJ(\Pi)]$ is Gorenstein if and only if $\Pi$ is pure; for $\Pi=\emptyset$ it is a polynomial ring. This proves the assertion on the Gorenstein property. In particular, the join-meet ring of the diamond with $s$ atoms, for which $P=\{p\}$ and $Q=\{q\}$, is Gorenstein with Hilbert series $(1+st+st^2+t^3)/(1-t)^2$; see also \cite[Proposition 1.3 and Theorem 1.6]{DEH}.
		
		If $s=3$, then $K[L]$ is the quotient of the Cohen--Macaulay ring $T_0[y_1,y_2,y_3]$, of dimension $r+3$, by the three quadrics $y_iy_j-x_px_q$, $1\le i<j\le3$, and it has dimension $r$. Adding to these quadrics a lift of a homogeneous system of parameters of $K[L]$, we get a homogeneous system of parameters of $T_0[y_1,y_2,y_3]$, which is a regular sequence \cite[Theorem 2.1.2]{BH}.
	\end{proof}
	
	The following example shows that, for a fixed diamond and a fixed rank, the Gorenstein property depends on the poset $X$.
	
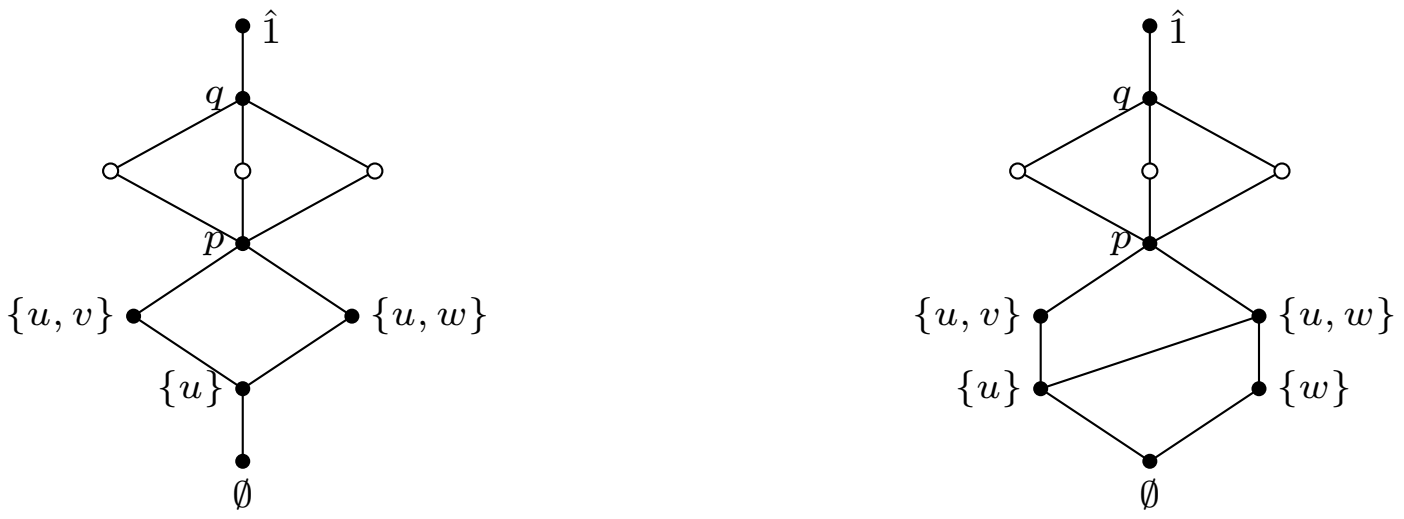
\begin{figure}[htbp]
		\centering
		\begin{tikzpicture}[x=0.76cm,y=0.48cm]
			\foreach \k/\offset in {1/0,2/6.0}{
				\begin{scope}[xshift=\offset cm]
					\foreach \n/\x/\y in {o/0/0,t/0/6,q/0/5,p/0/3,l/-.95/2,r/.95/2} \coordinate (\n) at (\x,\y);
					\foreach \n/\x/\y in {a/-1.15/4,b/0/4,c/1.15/4} \coordinate (\n) at (\x,\y);
					\foreach \s/\t in {l/p,r/p,p/a,p/b,p/c,a/q,b/q,c/q,q/t} \draw (\s)--(\t);
					\ifnum\k=1
					\coordinate (u) at (0,1);
					\foreach \s/\t in {o/u,u/l,u/r} \draw (\s)--(\t);
					\node[dot,label={[lab]left:$\{u\}$}] at (u) {};
					\node[lab] at (0,-1.25) {(a) $L_1$, with $u<v,\ u<w$ in $X_1$};
					\else
					\coordinate (u) at (-.95,1);
					\coordinate (w) at (.95,1);
					\foreach \s/\t in {o/u,o/w,u/l,u/r,w/r} \draw (\s)--(\t);
					\node[dot,label={[lab]left:$\{u\}$}] at (u) {};
					\node[dot,label={[lab]right:$\{w\}$}] at (w) {};
					\node[lab] at (0,-1.25) {(b) $L_2$, with $u<v$ and $w$ isolated in $X_2$};
					\fi
					\node[dot,label={[lab]left:$p$}] at (p) {};
					\node[dot,label={[lab]left:$q$}] at (q) {};
					\node[dot,label={[lab]below:$\emptyset$}] at (o) {};
					\node[dot,label={[lab]right:$\hat1$}] at (t) {};
					\node[dot,label={[lab]left:$\{u,v\}$}] at (l) {};
					\node[dot,label={[lab]right:$\{u,w\}$}] at (r) {};
					\foreach \n in {a,b,c} \node[wdot] at (\n) {};
			\end{scope}}
		\end{tikzpicture}
		\caption{The lattices $L_1$ and $L_2$ of Example~\ref{ex:singleton-purity}.}\label{fig:singleton-purity}
	\end{figure}

	\begin{example}\label{ex:singleton-purity}
		Let $Y$ be a poset with one element, and let $X_1$ and $X_2$ be the posets on $\{u,v,w\}$ with the relations $u<v$ and $u<w$, and with the only relation $u<v$, respectively. For $i=1,2$, let $L_i$ be the lattice obtained by placing a diamond with three atoms above $P_i=\cJ(X_i)$, identifying its least element $p$ with the greatest element of $P_i$, and by placing $Q=\cJ(Y)$ above the diamond, identifying its least element with the greatest element $q$ of the diamond; see Figure~\ref{fig:singleton-purity}. Two incomparable elements of $L_i$ lie in the same one of the three pieces $P_i$, $[p,q]$ and $Q$, and so do their meet and join; hence every sublattice of $L_i$ isomorphic to $N_5$ or to $M_3$ lies in one piece, $L_i$ is modular, and $[p,q]$ is its only diamond. The atoms of the diamond are alone in their fibres, and $\rk L_i=3+2+1=6$.
		
		The lattice $P_1$ has five elements, and its only incomparable pair is formed by $\{u,v\}$ and $\{u,w\}$, so $K[P_1]$ is a hypersurface with Hilbert series $(1+t)/(1-t)^4$. The lattice $P_2$ is isomorphic to $C_3\times C_2$, and its standard monomials of degree $N$ correspond to pairs of multichains of length $N$ in the two factors; their number is $\binom{N+2}{2}(N+1)=\binom{N+3}{3}+2\binom{N+2}{3}$, so that $\operatorname{Hilb}_{K[P_2]}(t)=(1+2t)/(1-t)^4$. Since $K[Q]$ is a polynomial ring in two variables, Proposition~\ref{prop:singleton-fibres} gives
		\[
		\operatorname{Hilb}_{K[L_1]}(t)=\frac{(1+t)^4}{(1-t)^6},\qquad\operatorname{Hilb}_{K[L_2]}(t)=\frac{(1+2t)(1+t)^3}{(1-t)^6}.
		\]
		The two maximal chains of $X_1$ have length one, whereas $X_2$ has the maximal chains $\{w\}$ and $\{u<v\}$. As $Y$ is pure, $K[L_1]$ is Gorenstein, while $K[L_2]$ is Cohen--Macaulay but not Gorenstein.
	\end{example}
	
	\section{Planar distributive lattices}\label{sec:planar}

	In this section a \emph{planar distributive lattice} is a set
	\[
	\Gamma=\{(k,l)\in\N^2:0\le k\le m,\ \mathrm{lo}_k\le l\le \mathrm{hi}_k\},
	\]
	ordered componentwise, where $\mathrm{lo}$ and $\mathrm{hi}$ are nondecreasing, $\mathrm{lo}_k\le\mathrm{hi}_k$, $\mathrm{lo}_0=0$ and $\mathrm{lo}_{k+1}\le\mathrm{hi}_k$ for $k<m$. It is a sublattice of $\N^2$, and its covers are unit steps. Indeed, if $(k,l)\le(k',l')$ in $\Gamma$, one can go from $(k,l)$ to $(k',l')$ by unit steps inside $\Gamma$: one moves up in the column $k$ to the height $\min\{\mathrm{hi}_k,l'\}$ and then one step to the right, which is allowed because $\mathrm{lo}_{k+1}\le\mathrm{hi}_k$ and $\mathrm{lo}_{k+1}\le\mathrm{lo}_{k'}\le l'$, and one repeats this until the column $k'$ is reached, where one finishes with vertical steps. So the rank of $(k,l)$ is $k+l$. A \emph{square} of $\Gamma$ is an interval of length two with two atoms; the squares are the sets $\{(i,j),(i+1,j),(i,j+1),(i+1,j+1)\}\subseteq\Gamma$, and two squares \emph{share an edge} if they have two common elements. As in the introduction, a square is \emph{isolated} if it shares no edge with another square.
	
	The next lemma describes the fibres of the atoms of the diamond obtained by adding a new atom to a square of $\Gamma$.
	
	\begin{lemma}\label{lem:insertion}
		Let $[p,q]$ be a square of $\Gamma$, with $p=(i,j)$ and $q=(i+1,j+1)$, and let $L=\Gamma\cup\{z\}$ be obtained by adding a new element $z$ with $p\lessdot z\lessdot q$. Then $L$ is a modular lattice whose only diamond is $[p,q]$, with atoms $z$, $a=(i+1,j)$ and $b=(i,j+1)$. Moreover $F_z=\{z\}$, $F_a=\{(k,l)\in\Gamma:k\ge i+1,\ l\le j\}$ and $F_b=\{(k,l)\in\Gamma:k\le i,\ l\ge j+1\}$.
	\end{lemma}
	
	\begin{proof}
		The elements below $z$ are $z$ and those of ${\downarrow}p$, and the elements above $z$ are $z$ and those of ${\uparrow}q$. Hence $L$ is a lattice, meets and joins of elements of $\Gamma$ are the same in $L$ and in $\Gamma$, and if $x=(k,l)$ is incomparable with $z$, then $x\wedge z=x\wedge p$ and $x\vee z=x\vee q$. Put $f(k,l)=k+l$ and $f(z)=i+j+1$. We claim that $f(x)+f(y)=f(x\wedge y)+f(x\vee y)$ for all $x,y\in L$. This holds in $\Gamma$, and it is clear if $x$ and $y$ are comparable. If $x=(k,l)$ is incomparable with $z$, then either $k\le i$ and $l\ge j+1$, or $k\ge i+1$ and $l\le j$; in the first case $x\wedge z=(k,j)$ and $x\vee z=(i+1,l)$, and the claim follows, and the second case is symmetric. Since $f$ is strictly increasing, $L$ has no sublattice $\{o,x,y,w,i\}$ isomorphic to $N_5$, with $o<x<w<i$ and $y$ incomparable with $x$ and $w$: otherwise $f(x)+f(y)=f(o)+f(i)=f(w)+f(y)$. So $L$ is modular \cite{De}.
		
		An interval of length two of $L$ not containing $z$ is an interval of $\Gamma$, so it has at most two atoms. If it contains $z$ and $z$ is one of its endpoints, then it has one atom, since $q$ is the only element covering $z$ and $p$ the only element covered by $z$; otherwise it is $[p,q]$. So $[p,q]$ is the only diamond of $L$. For $x=(k,l)\in\Gamma$, the element $(x\vee p)\wedge q$ lies in $\Gamma$, and it is $a$ if and only if $k\ge i+1$ and $l\le j$, and $b$ if and only if $k\le i$ and $l\ge j+1$.
	\end{proof}
	
	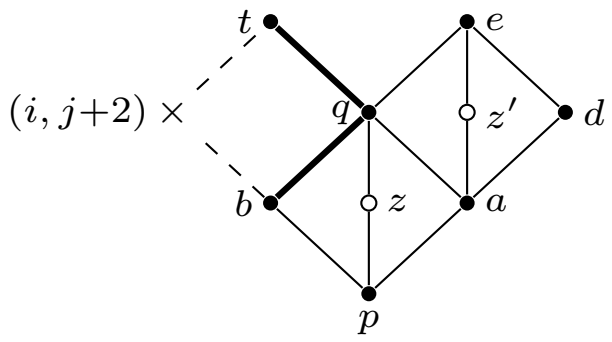
\begin{figure}[htbp]
		\centering
		\begin{tikzpicture}[x=0.65cm,y=0.6cm]
			\begin{scope}
				\foreach \n/\l/\x/\y/\p in {p/p/0/0/below,a/a/1/1/right,b/b/-1/1/left,q/q/0/2/left,d/d/2/2/right,e/e/1/3/right,t/t/-1/3/left} \node[dot,label={[lab]\p:$\l$}] (C\n) at (\x,\y) {};
				\node[wdot,label={[lab]right:$z$}] (Cz) at (0,1) {};
				\node[wdot,label={[lab]right:$z'$}] (Cz2) at (1,2) {};
				\node[lab] (Cm) at (-2,2) {$\times$};
				\node[lab,anchor=east] at (-2.15,2) {$(i,j{+}2)$};
				\foreach \s/\t in {p/a,p/b,a/q,a/d,d/e,q/e,p/z,z/q,a/z2,z2/e} \draw (C\s)--(C\t);
				\draw[very thick] (Cb)--(Cq)--(Ct);
				\draw[dashed] (Cb)--(Cm)--(Ct);
			\end{scope}
		\end{tikzpicture}
		\caption{The two squares sharing the edge $\{a,q\}$ in the proof of Theorem~\ref{thm:planarall}.}\label{fig:planar}
	\end{figure}
	
	We use the description of the fibres in both directions: for an isolated square all the fibres are singletons, while, if two squares share an edge and adding an atom to the first one gives a Cohen--Macaulay ring, adding an atom to the second one gives a join-meet ideal which is not even radical.
	
	\begin{theorem}\label{thm:planarall}
		Let $\Gamma$ be a planar distributive lattice. The following are equivalent:
		\begin{enumerate}
			\item[(a)] $K[L]$ is Cohen--Macaulay for every lattice $L$ obtained from $\Gamma$ by adding an atom to a square;
			\item[(b)] no two squares of $\Gamma$ share an edge;
			\item[(c)] $\Gamma$ has no interval isomorphic to $C_2\times C_3$.
		\end{enumerate}
		Moreover, if two squares of $\Gamma$ share an edge, then $K[L]$ is Cohen--Macaulay for at most one of the two corresponding lattices $L$.
	\end{theorem}
	
	\begin{proof}
		(b) implies (a). We first observe that, if $(k_1,l_2)$ and $(k_2,l_1)$ are incomparable elements of $\Gamma$, with $k_1<k_2$ and $l_1<l_2$, then $\Gamma$ contains the whole rectangle $\{(k,l):k_1\le k\le k_2,\ l_1\le l\le l_2\}$, since $\mathrm{lo}_k\le\mathrm{lo}_{k_2}\le l_1$ and $\mathrm{hi}_k\ge\mathrm{hi}_{k_1}\ge l_2$ for $k_1\le k\le k_2$. Let $[p,q]$ be an isolated square, with $p=(i,j)$, and let $L$, $a$ and $b$ be as in Lemma~\ref{lem:insertion}. If $(k,l)\in F_a$ is different from $a$, then $k\ge i+1$ and $l\le j$, with at least one strict inequality, and the rectangle spanned by $(k,l)$ and $b=(i,j+1)$ contains $[p,q]$ and a square sharing with $[p,q]$ its right or its lower edge, which is impossible. So $F_a=\{a\}$, similarly $F_b=\{b\}$, and $F_z=\{z\}$ by Lemma~\ref{lem:insertion}. Hence $K[L]$ is Cohen--Macaulay by Proposition~\ref{prop:singleton-fibres}.
		
		(a) implies (b). Suppose that the squares with lower corners $p=(i,j)$ and $a=(i+1,j)$ share an edge, and put $b=(i,j+1)$, $q=(i+1,j+1)$, $d=(i+2,j)$, $e=(i+2,j+1)$ and $t=(i+1,j+2)$, as in Figure~\ref{fig:planar}; the case of a horizontal edge is obtained by exchanging the coordinates. Let $L$ be obtained by adding $z$ to the first square, and suppose that $K[L]$ is Cohen--Macaulay, so that $I_L$ is unmixed. Let $D\in\cD(L)$ contain the closed set ${\downarrow}z=P\cup\{z\}$. Then $\rk D=r-1$ by Theorem~\ref{thm:HNBC}(b), $p\in D$, so $q\notin D$, and $D\subseteq P\cup\{z\}\cup Q$ by Lemma~\ref{lem:Bc}(a). Since $e$ covers $q$, we have $q\ne\hat1$ and $\rk({\downarrow}z)=\rk p+1\le r-2$; so $D$ meets $Q$, and the least element $t$ of $D\cap Q$ satisfies $r-1=\rk D\le\rk p+2+(r-\rk t)$, that is, $t$ covers $q$. The incomparable elements $d$ and $b$ have meet $p$ and join $e$, so $e\notin D$, since otherwise $b\in D$, against Lemma~\ref{lem:Bc}(a). Hence $t=(i+1,j+2)$. Moreover $(i,j+2)\notin\Gamma$, since otherwise $(i,j+2)$ and $a$ would be incomparable with meet $p$ and join $t$, and $a\in D$. Now let $L'$ be obtained by adding $z'$ to the second square, whose diamond is $[a,e]$, with atoms $d$, $q$ and $z'$. In $L'$ the interval $[b,t]$ is the chain $b\lessdot q\lessdot t$, because $(i,j+2)\notin\Gamma$ and $z'$ is not above $b$, and $b\ne a$, $t\ne e$. By Lemma~\ref{lem:HNfacts}(c), $q$ is not complemented in its fibre, so $I_{L'}$ is not radical by Theorem~\ref{thm:HNBC}(a), hence not unmixed by Theorem~\ref{thm:HNBC}(b), and $K[L']$ is not Cohen--Macaulay. This also proves the last assertion.
		
		(b) is equivalent to (c). Two squares sharing an edge form an interval isomorphic to $C_2\times C_3$. Conversely, an interval of $\Gamma$ isomorphic to $C_2\times C_3$ contains two intervals of length two with two atoms which share two elements, and these are squares of $\Gamma$.
	\end{proof}
	
	\begin{proof}[Proof of Theorem C]
		The first part is Theorem~\ref{thm:planarall}. Let $\Gamma=C_2\times C_3=\{(k,l):0\le k\le2,\ 0\le l\le1\}$, the lattice of the elements $p,a,b,q,d,e$ in Figure~\ref{fig:planar}. Adding $z$ to the square $[p,q]$ does not give a Cohen--Macaulay ring, since otherwise, by the proof of Theorem~\ref{thm:planarall}, $q$ would have the upper cover $(1,2)\notin\Gamma$. The other square is mapped to this one by the anti-automorphism $(k,l)\mapsto(2-k,1-l)$ of $\Gamma$, and the dual of a lattice has the same join-meet ideal.
	\end{proof}
	
	When all the squares are isolated, the incomparable pairs of $\Gamma$ are few, and we obtain a complete intersection.
	
	\begin{corollary}\label{cor:planar-complete-intersection}
		Let $\Gamma$ be a planar distributive lattice with $d$ squares, no two of which share an edge, and let $L$ be obtained from $\Gamma$ by adding an atom to a square. Then $I_L$ is generated by a regular sequence of $d+2$ quadrics, and $\operatorname{Hilb}_{K[L]}(t)=(1+t)^{d+2}/(1-t)^r$.
	\end{corollary}
	
	\begin{proof}
		By the observation at the beginning of the proof of Theorem~\ref{thm:planarall}, two incomparable elements of $\Gamma$ span a rectangle contained in $\Gamma$, and this rectangle is a square, since a larger rectangle contains two squares sharing an edge. So the incomparable pairs of $\Gamma$ are the pairs of atoms of its $d$ squares. Moreover, an element $(k,l)$ belongs to at most one such pair, since its only possible partners are $(k+1,l-1)$ and $(k-1,l+1)$, and if both belonged to $\Gamma$, they would span a rectangle with two squares sharing an edge. Hence $\Gamma$ is partitioned into the $d$ pairs and into singletons, and these blocks are totally ordered, since an element outside a pair is comparable with both elements of the pair and cannot lie between them. Every maximal chain of $\Gamma$ contains exactly one element of each block, so $|\Gamma|=r+1+d$, where $r$ is the rank of $\Gamma$ and of $L$. By the proof of Theorem~\ref{thm:planarall}, all the fibres of the atoms are singletons, so the new atom $z$ is incomparable only with $a$ and $b$, and $I_L$ is generated by $d+2$ quadrics. By Theorem~\ref{thm:HNA}, $I_L$ has height $|L|-r=d+2$, and as in the proof of Proposition~\ref{prop:singleton-fibres} its generators form a regular sequence. The Hilbert series is therefore $(1-t^2)^{d+2}/(1-t)^{|L|}=(1+t)^{d+2}/(1-t)^r$.
	\end{proof}

	\bigskip
	
	\begin{footnotesize}
		
		{\bf Declaration of competing interest.}  The authors declare that they have no known competing financial interests or personal relationships that could have appeared to influence the work reported in this paper.
		
		\medskip
		
		{\bf Data availability.} No data was used for the research described in the article.
		
	\end{footnotesize}
	\bigskip
	

\begin{thebibliography}{99}
		\bibitem{B} G.~Birkhoff, \emph{Lattice Theory}, revised edition, Amer. Math. Soc. Colloq. Publ.~25, Amer. Math. Soc., New York, 1948.
		\bibitem{BS} M.~P.~Brodmann and R.~Y.~Sharp, \emph{Local Cohomology: An Algebraic Introduction with Geometric Applications}, Cambridge Studies in Advanced Mathematics~60, Cambridge University Press, Cambridge, 1998.
		\bibitem{BH} W.~Bruns and J.~Herzog, \emph{Cohen--Macaulay Rings}, revised edition, Cambridge Studies in Advanced Mathematics~39, Cambridge University Press, Cambridge, 1998.
		\bibitem{CV} A.~Conca and M.~Varbaro, \emph{Square-free Gr\"obner degenerations}, Invent. Math. \textbf{221} (2020), 713--730.
		\bibitem{De} R.~Dedekind, \emph{\"Uber die von drei Moduln erzeugte Dualgruppe}, Math. Ann. \textbf{53} (1900), 371--403.
		\bibitem{DEH} R.~Dinu, V.~Ene and T.~Hibi, \emph{On the regularity of join-meet ideals of modular lattices}, J. Commut. Algebra \textbf{13} (2021), 479--488, \href{https://doi.org/10.1216/jca.2021.13.479}{doi:10.1216/jca.2021.13.479}. References to its statements use the numbering of \href{https://arxiv.org/abs/1806.05200}{arXiv:1806.05200}.
		\bibitem{EH} V.~Ene and T.~Hibi, \emph{The join-meet ideal of a finite lattice}, J. Commut. Algebra \textbf{5} (2013), 209--230.
		\bibitem{G} G.~Gr\"atzer, \emph{Lattice Theory: Foundation}, Birkh\"auser, Basel, 2011.
		\bibitem{M2} D.~R.~Grayson and M.~E.~Stillman, \emph{Macaulay2, a software system for research in algebraic geometry}, available at \url{https://macaulay2.com}.
		\bibitem{HH11} J.~Herzog and T.~Hibi, \emph{Monomial Ideals}, Graduate Texts in Mathematics~260, Springer, London, 2011.
		\bibitem{HHO} J.~Herzog, T.~Hibi and H.~Ohsugi, \emph{Binomial Ideals}, Graduate Texts in Mathematics~279, Springer, Cham, 2018.
		\bibitem{H} T.~Hibi, \emph{Distributive lattices, affine semigroup rings and algebras with straightening laws}, in: Commutative Algebra and Combinatorics, Adv. Stud. Pure Math.~11 (1987), 93--109.
		\bibitem{HN} T.~Hibi and F.~Navarra, \emph{Minimal primes and radicality of join-meet ideals of modular lattices with one diamond}, preprint, arXiv:2611.25997, 2026.
		\bibitem{Ho} M.~Hochster, \emph{Rings of invariants of tori, Cohen--Macaulay rings generated by monomials, and polytopes}, Ann. of Math. (2) \textbf{96} (1972), 318--337.
	\end{thebibliography}
\end{document}